\RequirePackage{iftex}
\ifPDFTeX\pdfoutput=1\relax\fi
\documentclass[aos]{imsart}

\newcommand{\paperref}[1]{\ref{#1}}
\newcommand{\papereqref}[1]{\eqref{#1}}

\ifdefined%
  \clearpage
  \specialsection*{Supplementary material}
  \setcounter{section}{0}%
  \renewcommand{\theHsection}{S\arabic{section}}%
  \renewcommand{\thesection}{S\arabic{section}}

The sample consists of \(n\) independent draws, or of independent Poisson counts at known
exposure \(t\). We write \(q=n\) or \(q=t\), \(m\) for the number of species with positive probability,
\(C_i\) for the counts, and \(D_n\) for the number of distinct species at fixed size.
The missing mass is \(M=\sum_i p_i\ind_{\{C_i=0\}}\), and the class \(\U_\varepsilon\) requires
\(|mp_i-1|\le\varepsilon\) on the support. We use \(\mathcal R_q(\varepsilon)\) for the minimax
mean squared error with unknown \(m\), and \(\Phi_1\) for the number of species seen exactly once.
Write \(Q(u)=(1+u)e^{-u}-e^{-2u}\), \(a_j=u^j/j!\), and
\[
 V_h(u)=\frac{e^{-2u}}u\left\{\sum_{j=2}^h j^2 a_j+
       \frac{(\sum_{j>h}j a_j)^2}{\sum_{j>h}a_j}\right\},\qquad K_h=\sup_{u>0}V_h(u).
\]
Section~\ref{sec:bands-proof} proves \papereqref{eq:band-upper} and Proposition~\paperref{prop:distinct-risk}. Section~\ref{sec:supp-lower} proves \papereqref{eq:band-lower} by perturbing support and masses. Section~\ref{sec:critical-value} proves Theorem~\paperref{thm:critical-value}, with Proposition~\paperref{prop:distinct-critical} in Section~\ref{sec:distinct-critical-proof}. Section~\ref{sec:supp-known} proves Corollary~\paperref{cor:known-bands} and Proposition~\paperref{prop:shrinking}.

\section{Estimators when the support size is unknown}\label{sec:bands-proof}

\subsection{The cost of an unknown species list}

Fix a mean count \(\lambda>0\) and let \(X\sim\Pois(\lambda)\).
All inner products in this subsection are expectations under this law.
For \(v\ge-\lambda\), the likelihood ratio for changing the mean by \(v\) is
\[
 L_v(x)=e^{-v}(1+v/\lambda)^x,\qquad
 A_j(x)=\left.\partial_v^j L_v(x)\right|_{v=0}.
\]
The Poisson generating function gives \(\langle L_v,L_w\rangle=e^{vw/\lambda}\)
for real \(v,w\). On each bounded complex disk in \(v\), a bound of the
form \(C B^X\) with finite second moment makes \(L_v\) analytic in \(L^2\).
Thus the \(A_j\) are orthogonal with
\(\|A_j\|^2=j!/\lambda^j\), \(A_0=1\) and \(A_1=X/\lambda-1\).
In particular \(L_{-\lambda}=e^\lambda\ind_{\{X=0\}}\) is the likelihood
ratio for a candidate species with probability zero. Allowing such a
species while keeping the mean intensity fixed gives the direction
\[
 W=L_{-\lambda}-1+\lambda A_1 .
\]
It is orthogonal to \(1,A_1\). For each \(h\geq1\), let
\(\mathcal H_h=\operatorname{span}\{W,A_2,\ldots,A_h\}\), with just \(W\)
when \(h=1\), and denote its orthogonal projection by \(P_h\).
These spaces and their projections depend on \(\lambda\).

Write \(s_0=e^{-\lambda}\),
\(Y=\ind_{\{X=1\}}-\lambda\ind_{\{X=0\}}\), and
\(Y^\circ=Y-s_0(X-\lambda)\). The latter is the residual after removing
the total-count direction. Since \(\langle Y,L_v\rangle=v e^{-\lambda-v}\),
\[
 \langle Y,A_j\rangle=s_0j(-1)^{j-1}\quad(j\geq1),\qquad
 \langle W,A_j\rangle=(-1)^j\quad(j\geq2).
\]
The Taylor series of \(L_{-\lambda}\) converges in \(L^2\). Removing from
\(W\) its projections onto \(A_2,\ldots,A_h\) leaves squared norm
\(\sum_{j>h}a_j\) and inner product \(-s_0\sum_{j>h}ja_j\) with \(Y\),
where \(a_j=\lambda^j/j!\). Consequently
\begin{equation}\label{eq:energy-bands}
 \|P_hY\|^2/\lambda=V_h(\lambda),\qquad
 \|Y^\circ\|^2/\lambda=Q(\lambda).
\end{equation}
The gap \(Q(\lambda)-V_h(\lambda)\) is \(e^{-2\lambda}/\lambda\) times
\(\sum_{j>h}a_j(j-\bar j)^2\), with \(\bar j=\sum_{j>h}ja_j/\sum_{j>h}a_j\).
Separating \(j=h+1\) from this sum strictly reduces the within-group
variance, and the sum tends to zero as \(h\to\infty\).
Thus \(V_h(\lambda)<V_{h+1}(\lambda)\uparrow Q(\lambda)\). Each \(V_h\)
is continuous, positive and bounded by \(Q\), which vanishes at zero and
infinity. Each maximum is attained in the interior, so \(K_h<K_{h+1}<K\)
and \(K_h\uparrow K\).

For numerical verification, all maximizers lie in \([1/2,3/2]\), as shown
below. On a subinterval \([l,r]\), an upper bound for \(V_h\) follows
from \papereqref{eq:profile-constants} by evaluating the prefactor and the tail
denominator at \(l\) and the two numerator sums at \(r\). All the sums
have positive coefficients. Bisection with outward rounding certifies the reported five-decimal
approximations to \(K_1,\ldots,K_5\). The programs for the numerical verifications in
this supplement are \codepkg.

\subsection{Estimators from the observed counts}

For \(\tau>0\) compute the preceding one-cell functions at \(\lambda=\tau\)
and put \(b_{\tau,h}=Y^\circ-P_hY\). It is orthogonal to
\(1,A_1,\ldots,A_h,W\). In particular
\(b_{\tau,h}(0)=\langle b_{\tau,h},L_{-\tau}\rangle=0\).
Its sum over species can therefore be computed without the species list.
As a function of \(x\), it is a linear combination of a polynomial of
degree at most \(h\) and the indicators of counts zero and one. Its
coefficients are smooth in \(\tau>0\), by the projection formulas above.
Moreover,
\begin{equation}\label{eq:flat-moments}
 \left.\partial_u^j \E_{\Pois(u)} b_{\tau,h}(X)\right|_{u=\tau}=0
 \qquad(0\leq j\leq h).
\end{equation}

The observed fraction \(D_n/n\) estimates
\(d(\lambda)=(1-e^{-\lambda})/\lambda\) near uniformity. This function
decreases strictly from one to zero. Set
\(\widehat\lambda=d^{-1}(D_n/n)\), using the continuous endpoint conventions
\(d^{-1}(1)=0,\ d^{-1}(0)=+\infty\).
Fix a smooth function \(w\) taking values in \([0,1]\), equal to one on
\([1/2,3/2]\) and zero off \([1/4,2]\). Use the estimator
\begin{equation}\label{eq:attainer-bands}
 \widehat M_h=\frac{\Phi_1}{n}
   -\frac{w(\widehat\lambda)}{n}\sum_{i:C_i>0}b_{\widehat\lambda,h}(C_i),
\end{equation}
clipped to \([0,1]\). A zero weight means a zero correction, also at the
endpoints. All the maximizers in \papereqref{eq:profile-constants} occur where
the cutoff equals one, since the derivative of \(Q\) gives
\(\sup_{\lambda\notin[1/2,3/2]}Q(\lambda)<0.55<V_1(0.8)\).
For \(h=1\) and \(\widehat\lambda\in[1/2,3/2]\), the rule reduces to
\(e^{-\widehat\lambda}\). Indeed, \(P_1Y=aW\) with
\(a=-s_0\lambda(1-s_0)/[1-(1+\lambda)s_0]\). Substituting this in
\eqref{eq:attainer-bands} and using \(D_n/n=d(\widehat\lambda)\) gives the identity.

\subsubsection{Multinomial covariances}
Consider a sequence with \(n/m=\lambda_n\to\lambda\in(0,\infty)\) and
\(\varepsilon_n\to0\), and put \(u_i=np_i\) on the support. All \(u_i\)
converge uniformly to \(\lambda\). For any two cell functions \(a,b\) of
the polynomial-plus-indicators form above, the limiting covariance of their
sums, divided by \(n\), is
\begin{equation}\label{eq:condition-cov}
 \frac{1}{\lambda}
 \left\{\operatorname{Cov}_\lambda(a,b)
 -\frac{\operatorname{Cov}_\lambda(a,X)\operatorname{Cov}_\lambda(b,X)}
 {\lambda}\right\}.
\end{equation}
The same holds when the cell functions have uniformly bounded degrees and
their coefficients converge uniformly to those of \(a,b\).
To verify this, for two different cells expand their joint probability
generating function \((1+[u_i(z-1)+u_j(y-1)]/n)^n\). Subtracting the
product of the two marginal generating functions leaves
\[
 -n^{-1}u_i(z-1)u_j(y-1)e^{u_i(z-1)+u_j(y-1)}+O(n^{-2})
\]
uniformly on any fixed complex bidisk. Derivatives at one give factorial
moments and coefficients at zero give the count indicators. Cauchy's
formula preserves the remainder on smaller disks. The factor
\(u(z-1)e^{u(z-1)}\) gives the covariance of the corresponding function
with a Poisson count of mean \(u\). Summing the diagonal limits and these
off-diagonal terms gives \eqref{eq:condition-cov}. The one-cell expansion
also gives an \(O(n^{-1})\) error for replacing any of these bounded-degree
expectations by its Poisson counterpart, uniformly on compact intensity
intervals.

\subsubsection{Estimating the intensity in the correction}
Put \(A=D_n/n\), \(\mu=\E A\). In the representation \(u_i=\lambda_n(1+\eta_i)\)
the \(\eta_i\) sum to zero and \(|\eta_i|\leq\varepsilon_n\).
Expanding \(1-e^{-u_i}\) around \(\lambda_n\) in the mean of \(A\)
gives \(\mu=d(\lambda_n)+O(\varepsilon_n^2+n^{-1})\), uniformly on
compact intensity intervals. Hence \(\tau=d^{-1}(\mu)\) differs from
\(\lambda_n\) by \(O(\varepsilon_n^2+n^{-1})\).
Write \(H(z)=n^{-1}\sum_i w(d^{-1}(z)) b_{d^{-1}(z),h}(C_i)\), with
coefficients extended smoothly by zero at the endpoints. Taylor expansion
in \eqref{eq:flat-moments} gives
\begin{equation}\label{eq:bias-bands}
 |\E H(\mu)|\leq C(\varepsilon_n^{h+1}+n^{-1}),\qquad
 \sqrt n\,\|H(A)-H(\mu)\|_2\longrightarrow0 .
\end{equation}
For the second assertion, the bounded-differences inequality gives
\(\|A-\mu\|_k=O_k(n^{-1/2})\) for every fixed \(k\).
To see why \(\E H'(\mu)\to0\), differentiate the \(j=0\) identity in
\eqref{eq:flat-moments} along \(u=\tau\). Its \(u\) derivative is
zero by the \(j=1\) identity. Formula~\eqref{eq:condition-cov}
gives \(\Var H'(\mu)=O(n^{-1})\). All fixed moments of \(H'(\mu)\)
and \(\sup_z|H''(z)|\) are bounded, by the compact coefficient support,
Jensen's inequality for the cell average, and the bounded moments of each
binomial count when \(u_i\) is bounded. Thus \(\|H'(\mu)\|_4=o(1)\)
by interpolation. Taylor's formula and the fourth and eighth moment
bounds for \(A-\mu\) prove the second assertion.

The bias of \(\Phi_1/n-M\) is
\(\sum_i p_i^2(1-p_i)^{n-1}=O(n^{-1})\), uniformly in \(p\).
By \eqref{eq:bias-bands} the correction bias is \(o(n^{-1/2})\) when
\(\sqrt n\,\varepsilon_n^{h+1}\to0\). At the fixed value \(\tau\), cell \(i\) contributes
\(\ind_{\{C_i=1\}}-u_i\ind_{\{C_i=0\}}\) before correction.
Applying \eqref{eq:condition-cov} to the corrected sum gives the limiting scaled variance
\begin{equation}\label{eq:variance-bands}
 \lambda^{-1}\|Y^\circ-w(\lambda)b_{\lambda,h}\|^2
 = V_h(\lambda)+(1-w(\lambda))^2[Q(\lambda)-V_h(\lambda)] .
\end{equation}
This is at most \(K_h\), including where \(w<1\).

If \(\lambda_n\to\infty\), \(A\leq1/\lambda_n\) and the weight \(w(\widehat\lambda)\) is eventually zero. If \(\lambda_n\to0\), \(1-\E A\leq
(n-1)\sum_i p_i^2/2=O(\lambda_n)\), by counting pairs of equal draws.
The cutoff then vanishes except on an event of exponentially small
probability, by bounded differences. In both cases the scaled
Good--Turing risk tends to zero. In detail, the empty-cell indicators
have nonpositive pairwise covariance, so
\(n\Var M\leq 2\lambda_n e^{-\lambda_n/2}\) eventually. Replacing a
draw changes \(\Phi_1\) by at most two. It has no effect when the old
and new labels are both absent from the other draws or when both occur
there at least twice. The Efron--Stein bound for \(\Var(\Phi_1)/n\) is
therefore at most \(C\min\{\lambda_n,(1+\lambda_n)e^{-\lambda_n/4}\}\),
by the binomial probabilities for those labels. Clipping bounds the loss
on the exceptional event by one. The compact and endpoint arguments
apply to a subsequence of every sequence of laws, proving the uniform
upper bound \papereqref{eq:band-upper} at fixed size.

At known exposure use the same rule with the observed total \(Z\) in place
of \(n\), returning one at \(Z=0\). Given \(Z=j\ge1\), the conditional
risk equals the fixed-size risk at sample size \(j\). On \(|j-t|\leq t^{2/3}\), the upper bound is
uniform by the same subsequence argument since \(j/t\to1\). The remaining
Poisson probability is exponentially small in \(t^{1/3}\). This proves
\papereqref{eq:band-upper} in the second experiment as well.

\subsection{Risk from the distinct count}
\begin{proof}[Proof of Proposition~\paperref{prop:distinct-risk}]
When \(\sqrt n\,\varepsilon_n^2\to0\), the estimator \(G(A)=e^{-d^{-1}(A)}\)
has worst-case risk \((K_1+o(1))/n\) over \(\U_{\varepsilon_n}\), with
\(G(0)=0,\ G(1)=1\).
On each compact intensity interval the preceding \(h=1\) calculation
applies with weight identically one there. For the limits \(\lambda_n\to0\) and \(\lambda_n\to\infty\), we use
boundedness of \(G',G''\) on \([0,1]\). Indeed \(d'(0)=-1/2\), and as
\(\lambda\to\infty\), \(G'(d(\lambda))=O(\lambda^2e^{-\lambda})\)
and \(G''(d(\lambda))=O(\lambda^4e^{-\lambda})\).
Uniformly in \(\lambda_n=n/m\),
\[
 |\mu-d(\lambda_n)|\leq C\lambda_n e^{-\lambda_n/2}
                   (\varepsilon_n^2+n^{-1}).
\]
Indeed \(0\leq e^{-u}-(1-u/n)^n\leq C u^2e^{-u}/n\) on \([0,n]\)
for \(n\geq4\), by expanding the logarithm on \(u\leq n/2\) and
using \(u^2/n\geq1\) elsewhere. Taylor expansion of \(1-e^{-u_i}\)
and \(\sum_i\eta_i=0\) give the other term. Since
\(G(d(\lambda_n))=1-\lambda_n d(\lambda_n)\), the bias and variance
bounds for \(M-(1-D_n/m)\) in Proposition~\paperref{prop:shrinking} and
Taylor expansion around \(\mu\) give, uniformly in \(p\),
\[
 \sqrt n\{G(A)-M\}
   =(G'(\mu)+\lambda_n)(D_n-\E D_n)/\sqrt n+o_{L^2}(1).
\]
For \(\lambda_n\to\infty\), negative covariance of empty cells gives
\(\Var(D_n)/n\leq e^{-\lambda_n/2}/\lambda_n\).
For \(\lambda_n\to0\), replacing one draw changes \(D_n\) by at most
one, and can affect it only if the old or the new label already occurs
among the other draws. This gives \(\Var(D_n)/n=O(\lambda_n)\).
The scaled risk tends to zero at both endpoints. Conditioning on the
Poisson total proves the same assertion at known exposure.

For the rate, the upper bound uses \(G(A)\) as above. Write \(\lambda=n/m\) and
\(\mu=\E A\). The bounded-differences inequality gives \(\Var A=O(1/n)\), while negative
covariance of empty cells gives \(\lambda^2\Var A\le
\lambda e^{-\lambda/2}/n\) for \(\varepsilon\le1/2\).
Since \(G(d(\lambda))=1-\lambda d(\lambda)\), the preceding bound on
\(|\mu-d(\lambda)|\) implies
\(|G(\mu)-(1-\lambda\mu)|\le C(\varepsilon^2+1/n)\).
Boundedness of \(G'\) and Proposition~\paperref{prop:shrinking} now give
\(\|G(A)-M\|_2=O(n^{-1/2}+\varepsilon^2)\), uniformly in \(m\).
Conditioning on \(Z\) gives the Poisson upper bound.

The exactly uniform class gives the \(q^{-1}\) lower bound. For the other
term, take an even \(m\) within one of \(n\). Under \(P\), half the
probabilities are \((1+\varepsilon)/m\) and half are
\((1-\varepsilon)/m\). Take \(B\) uniform with support size nearest to \(n/d^{-1}(\E_P D_n/n)\). Rounding and the one-cell Poisson
approximation give \(\E_B D_n-\E_P D_n=O(1)\) and
\(\E_B M=G(\E_P D_n/n)+O(1/n)\). On the other hand, expanding the
two empty-cell probabilities under \(P\) gives
\[
 \E_P D_n/n=d(1)-e^{-1}\varepsilon^2/2+O(\varepsilon^4+n^{-1}),
 \qquad
 \E_P M=e^{-1}(1-\varepsilon^2/2)+O(\varepsilon^4+n^{-1}).
\]
As \(G'(d(1))=1/(e-2)\), the target means differ by
\[
 \E_P M-\E_B M=\frac{3-e}{2e(e-2)}\,\varepsilon^2
                 +O(\varepsilon^4+n^{-1}).
\]
The laws of \(D_n\) approach each other in total variation.
By \eqref{eq:condition-cov} both have
\(\Var(D_n)/n\to e^{-1}-2e^{-2}>0\).
The uniform lattice local limit theorem
\citep[Theorem~2.1]{HJ} approximates both point probabilities within any
fixed number of standard deviations of the mean by the same normal
density on the lattice with error \(o(n^{-1/2})\). Summing on this
interval and using Chebyshev's inequality on its tails gives the claim.
Both target variances are \(O(1/n)\) by negative covariance of empty cells.
If \(\sqrt n\,\varepsilon^2\to\infty\), classifying a rule's output by
the nearer target mean shows that its larger mean squared error is
at least a constant times \(\varepsilon^4\). Indeed, the sum of testing
errors is at least one minus the total variation distance, whereas each
target differs from its mean by less than one quarter of the mean separation
with probability tending to one. Together with the uniform-model bound this proves the
rate on every subsequence.

At exposure \(t\) construct the two laws using \(n=\lfloor t\rfloor\).
Write \(M_j\) for the missing mass after \(j\) draws. For fixed \(L>0\),
on \(|j-t|\le L\sqrt t\), the increments
\(\E(D_{j+1}-D_j)=\E M_j\) tend uniformly to \(e^{-1}\) under either law.
The conditional means of \(D_Z\) given \(Z=j\) therefore differ by
\(o(\sqrt t)\) uniformly on this window, and the same conditional
variance limit holds. The local limit argument gives total variation
distance \(o(1)\) there. Both laws have the same Poisson total, so letting
\(L\to\infty\) gives the result for the joint observation.
Replacing \((1-p_i)^n\) by \(e^{-tp_i}\) changes each target mean by
\(O(1/t)\), and independent empty cells give variances \(O(1/t)\).
The preceding testing bound applies.
\end{proof}

\section{Lower bounds with a hidden support}\label{sec:supp-lower}

To obtain the \(W\) contribution, the construction must let a candidate
species be absent from the population. We first construct independent
counts on a known list of candidate labels, then normalize their random
intensities. The estimator knows the candidate list but cannot tell from
a zero count whether that label has positive probability.

\subsection{Transferring the experiment}
Fix \(\lambda>0\), put \(N=\lceil(q+4\sqrt q\log q)/\lambda\rceil\) and
\(s=N\lambda\). Given a scalar parameter \(z\), let the \(N\) intensities
\(\xi_i\) be independent with a common distribution of mean exactly
\(\lambda\). The laws below have positive intensities within
\(\lambda(1\pm C\delta_q)\), a zero-intensity probability \(o(1)\)
uniformly in \(z\), and \(\delta_q\log q\to0\).
Observe independent \(X_i\sim\Pois(\xi_i)\) given the intensities.
Let \(S=\sum_i\xi_i,\ Z=\sum_iX_i\), and set \(p_i=\xi_i/S\), using an arbitrary
point mass if \(S=0\). We will check \(p\in\U_{\varepsilon_q}\) for
each construction. Write \(V=\sum_i\xi_i\ind_{\{X_i=0\}}\), so that
\(V=S M(p,X)\) even at \(S=0\). The mean constraint and
\(\sup_z\Var_z(\xi_i)=o(1)\) give \(\|S-s\|_2=o(\sqrt q)\).

For either experiment there is a randomized estimator \(T\) based on these counts such that
\begin{equation}\label{eq:random-transfer}
 s^{-1/2}\|sT-V\|_2\ \leq\
       \sqrt{s\,(\mathcal R_q(\varepsilon_q)+q^{-2})}+o(1).
\end{equation}
Indeed, take a rule within \(q^{-2}\) of the stated minimax risk.
Use \(J=q\) at fixed size, or generate an independent \(J\sim\Pois(q)\)
at known exposure. Given the intensities and \(Z\), a random ordering of
the observed labels has the law of \(Z\) independent draws from \(p\).
Use the rule on the first \(J\) draws when \(J\leq Z\), subtract
\((D_Z-D_J)/N\) and clip to \([0,1]\). Return zero if \(J>Z\).
Except on an event of probability \(O(e^{-c_\lambda\log^2 q})\),
\[
 |S-s|,\ |Z-S|,\ |J-q|\ \leq\ \sqrt q\log q .
\]
These bounds follow from Hoeffding's inequality for \(S\), conditional on
\(z\), and Poisson tail bounds for the totals, using \(S=O(q)\) deterministically. When these three bounds hold, \(J\leq Z\) and \(Z-J=O(\sqrt q\log q)\). The missing mass removed between
the two samples is the sum of the probabilities of their newly seen species.
Each differs from \(1/N\) by at most
\(C_\lambda(\delta_q+\log q/\sqrt q)/q\). Thus the error in the subtraction
is \(o(q^{-1/2})\). Conditional on the intensities, one may couple the
ordered observations to an infinite iid sequence independent of \(J,Z\).
Conditional on any admissible vector of intensities, the risk on the first
\(J\) draws of this infinite sequence is bounded by the chosen minimax risk plus
\(q^{-2}\). Restricting its squared error
to \(J\le Z\) can only decrease that bound. The original rule and the transferred
estimate may both be clipped to \([0,1]\). Thus the complementary tail event adds
\(o(q^{-1})\) to their mean squared error. The same bound applies if the prior
produces an inadmissible normalized law with probability \(o(q^{-1})\). Finally \(|sM(p,X)-V|\leq|s-S|\), which proves
\eqref{eq:random-transfer}.

\subsection{An information inequality before normalization}
For one cell let \(f_z\) be the density of \(X\) relative to \(\Pois(\lambda)\),
\(g_z=\partial_z f_z\), and
\(\bar V_z(X)=\E[\xi\ind_{\{X=0\}}\mid z,X]\). On an interval of
half-width \(a\) centered at \(z_0\) use the density
\(\psi(z)=a^{-1}\cos^2(\pi(z-z_0)/(2a))\), zero elsewhere.
With expectations under \(\Pois(\lambda)\),
put \(I_z=\E[g_z^2/f_z]\) and
\(\gamma_z=\E[g_z(\ind_{\{X=1\}}-\bar V_z)]\). For every bounded \(T\),
\begin{equation}\label{eq:array-info}
 \frac{\E(sT-V)^2}{s}\ \geq\
 \frac{1}{\lambda}\frac{(\int\gamma_z\psi(z)\,dz)^2}
 {\int I_z\psi(z)\,dz+\pi^2/(Na^2)} .
\end{equation}
To see this, integrate the observed joint score
\(\psi'/\psi+\sum_i g_z(X_i)/f_z(X_i)\) against
\(sT-\sum_i\ind_{\{X_i=1\}}\). Integration by parts gives zero as \(\psi\) vanishes at both endpoints; the same holds conditional on independent randomization.
Each cell's singleton indicator minus its target has mean zero given \(z\).
Its expected product with its own cell score is \(\gamma_z\), and all
cross-cell products vanish. The second moment of the joint score is
\(\pi^2/a^2+N\int I_z\psi\). Cauchy--Schwarz gives \eqref{eq:array-info}.
This argument also permits component intensities that depend on \(z\),
as used below. The densities there are bounded below relative to
\(\Pois(\lambda)\), and their derivatives have finite second moments.
These bounds justify the integrations.

\subsection{Exactly uniform laws}
First recover the \(K_1\) lower bound even at zero tolerance. At each
candidate label take intensity zero with probability \(z\), and
\(\lambda/(1-z)\) otherwise. Every normalized law is uniform on its
positive cells. Center the cosine prior at \(\eta=(\log q)^{-3}\) with
half-width \(a=\eta/2\). The mean intensity is \(\lambda\), and the
transfer argument applies with \(\delta_q=2\eta\) for large \(q\).
Set \(v_z=\lambda z/(1-z)\). Then
\[
 f_z=(1-z)L_{v_z}+zL_{-\lambda},\qquad
 g_z=L_{-\lambda}-L_{v_z}+\frac{\lambda}{1-z}L'_{v_z}
       \ \longrightarrow\ W \quad\text{in } L^2.
\]
The convergence is uniform on the shrinking window. There \(f_z\to1\)
pointwise and \(f_z\geq(1-z)e^{-v_z}\). The bounded posterior mean
\(\bar V_z\) tends pointwise to \(\lambda\ind_{\{X=0\}}\).
Thus the integrated \(\gamma_z,I_z\) tend to \(\langle Y,W\rangle,\|W\|^2\),
respectively, by dominated convergence and \(L^2\) convergence. Since
\(Na^2\to\infty\), \eqref{eq:random-transfer}--\eqref{eq:array-info}
give the lower bound \(V_1(\lambda)\) at each \(\lambda\).

\subsection{Higher-order departures}
Suppose \(\sqrt q\,\varepsilon_q^h\to\infty\). Use
\(\delta=\min\{\varepsilon_q/(4h),(\log q)^{-2}\}\) and intensities
\(\lambda(1+\ell\delta)\), \(0\leq\ell\leq h\), together with a zero
state denoted by \(\dagger\). The ratio of any two positive intensities is
at most \(1+h\delta\). Normalizing by \(S\) therefore gives
\(|mp_i-1|\leq h\delta\) on the actual support, for every realization.
Give each \(\ell=1,\ldots,h\) baseline weight \(w_\ell=1/[2(h+1)]\),
give \(\dagger\) weight \(w_\dagger=\sum_{\ell=1}^h w_\ell\ell\delta\),
and assign the remaining weight to \(\ell=0\). These weights have mean
intensity \(\lambda\).

Approximate \(A_j\), \(2\leq j\leq h\), and \(W\) by
\begin{align*}
 A_{j,\delta}
  &=(\lambda\delta)^{-j}\sum_{\ell=0}^j(-1)^{j-\ell}
                       \binom j\ell L_{\ell\lambda\delta},\\
 W_\delta&=L_{-\lambda}-1+\delta^{-1}(L_{\lambda\delta}-1).
\end{align*}
These converge in \(L^2\) by analyticity. In each contrast the coefficients
sum to zero and their intensity-weighted sum is zero as well. Given any
nonzero \(g\in\mathcal H_h\), make the corresponding contrast \(g_\delta\)
by these replacements, with coefficients \(\alpha_\ell,\alpha_\dagger\).
Those at positive states are \(O_g(\delta^{-h})\), and
\(\alpha_\dagger=O_g(1)\). Change the weights to \(w_k+z\alpha_k\).
For \(|z|\leq a=c_g\delta^h\) a sufficiently small fixed \(c_g>0\)
keeps every weight at least half its baseline value. The mean is still
\(\lambda\) for every \(z\), with zero-state probability \(O_g(\delta)\).

Here \(g_z=g_\delta\to g\) in \(L^2\). The densities \(f_z\) are bounded
below by a fixed positive base-state weight and tend pointwise to one
uniformly in \(z\). The bounded posterior means tend pointwise to
\(\lambda\ind_{\{X=0\}}\). Consequently \(\int I_z\psi\to\|g\|^2\)
and \(\int\gamma_z\psi\to\langle Y,g\rangle\). Since \(N\delta^{2h}\to\infty\),
the prior score term vanishes. Equations~\eqref{eq:random-transfer}
and \eqref{eq:array-info} give
\(\liminf_q q\mathcal R_q(\varepsilon_q)\geq
\langle Y,g\rangle^2/(\lambda\|g\|^2)\).
Optimizing over this finite-dimensional space gives \(V_h(\lambda)\).
The supremum over \(\lambda>0\) proves \papereqref{eq:band-lower}.

\section{The exact risk at a critical scale}\label{sec:critical-value}

Fix \(H=h+1\ge2\) and \(\sqrt q\,\varepsilon_q^H\to c\in(0,\infty)\).
The lower moments of the relative probability errors can be learned from
the counts. We first remove their contribution to the bias. We then construct alternatives with matching lower moments for which the difference in the \(H\)th moments approaches the largest value compatible with that match. Write \(r(L)\) for the minimax mean squared error from one \(N(\mu,1)\) observation when \(0\le\mu\le L\)
\citep{CS}.

\subsection{The bounded normal mean risk}
We use three elementary properties of \(r(L)\). The function \(r\) is continuous in \(L\). Bounded continuous rules have worst-case risks arbitrarily close to \(r(L)\), and \(r(L)\) is the supremum of the Bayes risks over finite priors on \([0,L]\). To see these facts, clip actions to \([0,B]\) for all
\(L\le B\). The risk functions are uniformly Lipschitz in the true mean
on this interval, since the normal location densities are Lipschitz in
\(L^1\) and the loss is bounded and Lipschitz in the mean. Approximating \([0,L]\) by a grid of mesh \(\delta\) changes the risk by \(O_B(\delta)\). Finite-parameter minimax duality gives a least
favorable prior on the grid. Its posterior mean is a bounded continuous
minimax rule there, by strict convexity of squared error and positivity
of the normal densities. The same Lipschitz bound gives continuity in
the endpoint. We have \(r(0)=0\), \(r(L)\leq1\), and \(r(L)\to1\) as
\(L\to\infty\). For the last limit the cosine-squared prior on \([0,L]\)
gives the information lower bound \(1/(1+4\pi^2/L^2)\).

\subsection{The learnable part of the leading bias}
Let \(\lambda_n=n/m\to\lambda\in(0,\infty)\) at fixed size.
Write \(\epsilon=\varepsilon_n,\ \eta_i=mp_i-1,\ X_i^*=\eta_i/\epsilon\),
and denote the average over the \(m\) positive species by an overline.
Let \(T_h,T_H\) be the raw rules in \eqref{eq:attainer-bands} with
weight one, before clipping. The bias of \(T_h\) is
\(-\beta(\lambda_n)\overline{\eta^H}+o(n^{-1/2})\), where
\[
 \beta(\lambda)=\frac{\lambda^{H-1}}{H!}\langle b_{\lambda,h},A_H\rangle
 =\frac{(-1)^H\lambda^{H-1}e^{-\lambda}}{H!}
       \left(\frac{\sum_{j>h}ja_j}{\sum_{j>h}a_j}-H\right).
\]
Indeed, expand the one-cell expectation in \eqref{eq:flat-moments}
through degree \(H\) about \(\tau=d^{-1}(\E D_n/n)\).
Since \(\tau-\lambda_n=O(\epsilon^2+n^{-1})\), averaging
\((u_i-\tau)^H\) gives \(\lambda_n^H\overline{\eta^H}
+O(\epsilon^{H+1}+n^{-1})\). The one-cell Poisson approximation and
\eqref{eq:bias-bands} give the stated bias. The formula for the inner
product follows from the one-cell projection.

Put \(\kappa_H=2^{1-H}\) and write
\(p_{<H}(x)=x^H-\kappa_H\cos(H\arccos x)\). The Chebyshev polynomial has
leading coefficient \(2^{H-1}\), so \(p_{<H}\) has degree less than
\(H\) and \(|x^H-p_{<H}(x)|\le \kappa_H\) on \([-1,1]\).
The quantity \(s_p=\overline{p_{<H}(X^*)}\) has a bounded consistent
estimate \(\widehat s_p\). The zeroth moment equals one and the first moment equals zero. For \(2\le j<H\), estimate
\(\overline{(X^*)^j}\) by clipping the following statistic to \([-1,1]\),
where \((C)_k=C(C-1)\cdots(C-k+1)\) denotes the falling factorial:
\[
 \frac{1}{n\epsilon^j}\sum_i\sum_{k=0}^j
    \binom jk(-1)^{j-k}\widehat\lambda^{-k}(C_i)_{k+1}.
\]
Each \(n^{-1}\sum_i(C_i)_{k+1}\) equals \(n^{-1}\sum_i u_i^{k+1}
+O_p(n^{-1/2})\) by the one-cell means and \eqref{eq:condition-cov}.
For a fitted intensity in a compact neighborhood of \(\lambda\), the
resulting error after division by \(\epsilon^j\) is \(o_p(1)\).
The remaining expression is
\(\sum_i p_i[(u_i/\widehat\lambda-1)/\epsilon]^j\).
Since \(\widehat\lambda-\lambda_n=O_p(\epsilon^2+n^{-1/2})=o_p(\epsilon)\),
the arguments in brackets differ uniformly from \(X_i^*\) by \(o_p(1)\).
Replacing the size-biased weights \(p_i=(1+\eta_i)/m\) by \(1/m\)
costs \(o_p(1)\) as well. This proves consistency, also in \(L^2\)
after clipping. These statistics use only positive counts.

\subsection{An attainable normal experiment}\label{sec:critical-upper}
Center the lower-degree rule by taking
\(\widetilde T_h=T_h+\epsilon^H\beta(\widehat\lambda)\widehat s_p\).
Write \(\Delta=V_H(\lambda)-V_h(\lambda)>0\), and pass to a subsequence
on which \(\overline{(X^*)^H}-s_p\to b\in[-\kappa_H,\kappa_H]\).
Writing \(t=c\beta(\lambda)b\), the joint limit is
\begin{equation}\label{eq:two-observables}
 \big(\sqrt n(\widetilde T_h-M),\,\sqrt n(T_H-\widetilde T_h)\big)
 \ \Longrightarrow\
 \big(-t+\sqrt{V_h(\lambda)}\,Z_1,\, t+\sqrt{\Delta}\,Z_2\big),
\end{equation}
where \(Z_1,Z_2\) are independent standard normals. In this calculation
the fitted coefficients may be extended smoothly with compact support
outside a neighborhood of \(\lambda\). Equation~\eqref{eq:bias-bands}
replaces them by deterministic coefficients at an \(o_{L^2}(n^{-1/2})\)
cost for the two raw rules. The bounded moment estimate and the bias
expansion above give the two means. The conditional
covariance calculation \eqref{eq:condition-cov} gives orthogonal
residuals \(P_hY\) and \((P_H-P_h)Y\), hence the displayed variances
and convergence of the second moments.

For joint normality, consider any fixed linear combination of the
deterministic cell terms, with summands \(F_i(X_i)\) and independent
\(X_i\sim\Pois(u_i)\), \(u_i=np_i\). Conditioning on the total
\(\sum_iX_i=n\) gives the multinomial counts. Fourier inversion in this
total expresses the conditional characteristic function of
\(\sum_i(F_i-\E F_i)/\sqrt n\) as a ratio of integrals over \([-\pi,\pi]\).
The numerator integrand is the product of the characteristic functions
of \(\theta(F_i-\E F_i)/\sqrt n+v(X_i-u_i)\), and the denominator uses \(\theta=0\).
At \(v=s/\sqrt n\) the centered expansion through second order converges
to the joint Gaussian integrand for each \(s\), since all third moments
are bounded. For domination, the probabilities of zero and one are
uniformly bounded below, and \(|F_i(1)-F_i(0)|\) is bounded above.
These two atoms bound the squared modulus of each factor by
\(1-2\Pr(X_i=0)\Pr(X_i=1)
[1-\cos(v+\theta(F_i(1)-F_i(0))/\sqrt n)]\).
For \(C_\theta/\sqrt n\le |v|\le\pi\) the product is therefore at most
\(\exp(-c_\lambda n v^2)\) in modulus, taking \(C_\theta\) large enough.
Integration gives the Gaussian covariance after projection off the
total, as in \eqref{eq:condition-cov}. The difference between the
conditional and unconditional centering is \(O(1)\) before division by
\(\sqrt n\), by the one-cell expansion. This proves \eqref{eq:two-observables}.

In the second coordinate of \eqref{eq:two-observables} the standardized
mean belongs to the interval centered at zero with length
\(L=2\kappa_Hc|\beta|/\sqrt\Delta\). Translation gives the same scalar minimax
risk \(r(L)\). Let \(\delta\) be a bounded continuous rule on this centered
problem within \(\gamma>0\) of the optimum.
Add \(\sqrt{\Delta/n}\,\delta(\sqrt{n/\Delta}(T_H-\widetilde T_h))\)
to \(\widetilde T_h\).
Independence in \eqref{eq:two-observables} bounds its limiting scaled
risk by \(V_h+\Delta[r(L)+\gamma]\). Convergence of second moments in
that display gives the uniform integrability needed for the risk limit.
To implement the rule over a compact intensity interval, evaluate
\(\Delta\) at \(\widehat\lambda\). A rule chosen at one \(\lambda\)
still achieves the local bound within \(2\gamma\) on a neighborhood,
by continuity of \(r\), the normal risk and the coefficients. Take a
finite cover and average these rules with continuous weights summing to
one, evaluated at \(\widehat\lambda\). Convexity preserves the bound.
Multiply the correction to Good--Turing by \(w(\widehat\lambda)\) and clip the resulting estimator to \([0,1]\). On the transition intervals the corrected rule and Good--Turing each have limiting risk at most \(Q(\lambda)+O(\gamma)\), where \(Q<0.55\). Uniform integrability permits replacing the fitted weight by its limit. The endpoint
and Poisson conditioning arguments used for \papereqref{eq:band-upper} apply
as before. When a fitted intensity is outside the cutoff support, the
correction is defined to be zero. Letting \(\gamma\downarrow0\) gives
the stated upper bound, since \(v=A_H-P_hA_H\) satisfies
\[
 \|v\|^2=H!/\lambda^H-\left(\sum_{j\ge H}\lambda^j/j!\right)^{-1},\qquad
 \sqrt\Delta=\frac{|\langle Y,v\rangle|}{\sqrt\lambda\,\|v\|},
 \qquad
 \beta=\frac{\lambda^{H-1}}{H!}\langle Y,v\rangle .
\]
The norm follows by projecting \(A_H\) onto the component of \(W\)
orthogonal to \(A_2,\ldots,A_h\). In particular \(L=c\,\ell_H(\lambda)\).

\subsection{Alternatives attaining the full interval of means}\label{sec:critical-lower}
We need two distributions for the relative errors that share their first
\(H-1\) moments. Use the nodes \(x_s=\cos(s\pi/H)\), \(0\le s\le H\),
and the signed weights \(w_s=1/\prod_{j\ne s}(x_s-x_j)\). Lagrange
interpolation and comparison of the leading coefficients give
\(\sum_s w_s x_s^j=0\) for \(0\le j<H\). The signs of \(w_s\) alternate.
Normalize the positive and negative parts separately to probability laws \(\nu_+\) and \(\nu_-\). They match
through degree \(H-1\), and their common mean is zero by symmetry of
the nodes and of the absolute weights. At each node
\(\cos(H\arccos x_s)=(-1)^s\). Hence their \(H\)th moments differ by
\(2\kappa_H\), the maximum allowed by uniform approximation with
\(p_{<H}\).

Use the \(N\) candidate labels in \eqref{eq:random-transfer}. Take
parameters \(a\ge0,\ b\in[0,1],\ t_2,\ldots,t_h\in\mathbb R\). Each
intensity is zero with probability \(\rho=a/\sqrt N\). Conditional on
being positive take it to be \(\lambda(1+dJ)/(1-\rho)\), where
\(d=\varepsilon_q(1-N^{-1/8})\). For fixed \(0<\zeta<1\), give \(J\) the baseline law
\[
 (1-\zeta)[(1-b)\nu_-+b\nu_+]+\zeta(\nu_-+\nu_+)/2 .
\]
For each \(2\le j\le h\), choose numbers \(u_{j,s}\) with
\(\sum_s u_{j,s}x_s^i=0\) for \(i<j\) and \(\sum_s u_{j,s}x_s^j=j!\).
The Vandermonde system on any \(j+1\) nodes is invertible. Add
\(\sum_{j=2}^h t_j u_{j,s}/[\sqrt N(\lambda d)^j]\) to the mass of
node \(s\). These adjustments preserve total mass and mean. They vanish
uniformly over any finite set of parameters since \(\sqrt N\,d^h\to\infty\),
and each starting mass has a positive lower bound independent of \(b\).
In particular, the adjusted weights are nonnegative for all sufficiently
large \(N\), and the mean intensity is exactly \(\lambda\).

With probability \(1-O(\exp(-c_0N^{3/4}))\) there are at least \(N/2\)
positive labels and their mean \(\bar J\) satisfies
\(|\bar J|\le N^{-1/8}/4\), by Hoeffding's inequality. Each
normalized positive probability then has
\(|mp_i-1|=d|J_i-\bar J|/(1+d\bar J)\leq\varepsilon_q\).
The exceptional probability is \(o(1/q)\), so a clipped rule adds
\(o(1/q)\) to the risk in the transfer argument. The positive intensities
are within \(O(d+N^{-1/2})\) of \(\lambda\), and the full intensity law
has variance \(o(1)\). Thus \eqref{eq:random-transfer} holds for these
alternatives in both sampling experiments.

For a single count let \(f\) be its density relative to \(\Pois(\lambda)\)
and \(f_*\) the density when all parameters are zero. Taylor expansion
of \(L_v\) in \(L^2\), using \(\sqrt N\,d^H\to c/\sqrt\lambda\), gives
\[
 \sqrt N(f-f_*)\ \longrightarrow\
 g=aW+\sum_{j=2}^h t_j A_j + b(1-\zeta)\,2\kappa_H k A_H,\qquad
 k=\lambda^{H-1/2}c/H! .
\]
Indeed, differentiating the zero-state weight and the mean of the positive
states yields \(W\) in the limit \(d\to0\). The contrasts \(u_{j,s}\)
cancel all powers below \(j\) and give \(A_j\) in degree \(j\).
The difference \(\nu_+-\nu_-\) cancels through degree \(H-1\) and gives
\(2\kappa_H\) in degree \(H\). Taylor remainders for these finite sums
vanish after the indicated rescaling. The density \(f_*\to1\) pointwise
and is bounded below uniformly by a positive constant, since one of its
nodes has \(x_s\ge0\) and positive baseline weight.

For any finite prior on \((a,b,t_2,\ldots,t_h)\), the joint product likelihood ratios
relative to independent counts with density \(f_*\) converge under this
baseline law to
\(\exp(\langle g,Z\rangle-\|g\|^2/2)\), where \(Z\) is standard normal
on \(\mathcal H_H\) in orthonormal coordinates. Indeed the score vectors
\(\sqrt N(f/f_*-1)\) have limiting Gram matrix \(\langle g,g'\rangle\)
under the baseline and uniformly integrable squared norms. Both facts
follow from \(L^2(\Pois(\lambda))\) convergence of \(\sqrt N(f-f_*)\)
and the lower bound on \(f_*\). Thus the sums of the linear terms in the
log likelihood expansion satisfy the joint central limit theorem, the
quadratic sums tend to \(\|g\|^2\), and \(\max_i|f(X_i)/f_*(X_i)-1|\to0\)
in probability. The product likelihood ratios have bounded second
moments since \(\E_*(f/f_*-1)^2=O(N^{-1})\).

The random target also has a simple limit. Write \(N_0=\sum_i\ind_{\{X_i=0\}}\).
For a zero count the posterior intensity is
\(\E(\xi\mid X=0)=\lambda f(1)/f(0)\), by the Poisson probabilities
of zero and one. Conditional on the counts at each parameter, the
latent intensities are independent, and the expected conditional
variance of \(V\) is at most \(N\Var(\xi)=o(N)\).
Put \(v_*=\lambda f_*(1)/f_*(0)\), an explicitly known baseline value.
The one-cell likelihood expansion at \(x=0,1\) gives
\[
 \sqrt N\{\lambda f(1)/f(0)-v_*\}
 = \frac{\lambda}{f(0)}\{g_N(1)-[f_*(1)/f_*(0)]g_N(0)\},
\]
where \(g_N=\sqrt N(f-f_*)\). The right-hand side tends to
\(\lambda[g(1)-g(0)]\).
Under each alternative \(N_0\) is binomial with success probability
\(e^{-\lambda}f(0)\), so \(N_0/N\to e^{-\lambda}\) in \(L^2\).
Subtracting \(v_*N_0\) and using the conditional variance bound now gives
\[
 (V-v_*N_0)/\sqrt N\ \longrightarrow\
 e^{-\lambda}\lambda[g(1)-g(0)]=\langle Y,g\rangle
 \qquad\text{in }L^2 .
\]
Thus \eqref{eq:random-transfer} bounds the scaled original minimax risk
from below by \(1/\lambda\) times the Bayes risk for estimating
\(\langle Y,g\rangle\) from a normal vector with mean \(g\) and identity
covariance. In detail, \(v_*N_0\) is observable. After subtracting
it, the \(L^2\) approximation transfers the Bayes lower bound for the
finite set of target values. Its optimal risk converges since the
minimum posterior squared loss, multiplied by the mixture likelihood,
is continuous in the finite likelihood vector and bounded by a constant
times its sum. The second moment bound gives uniform integrability.

Take orthonormal coordinates on \(\mathcal H_h\) and the additional
axis \(e'=v/\|v\|\). The Gaussian observations in these coordinates
are independent. The last mean ranges over
\([0,(1-\zeta)c\ell_H(\lambda)]\). Independently of this mean, the
projection of \(g\) on \(\mathcal H_h\) can be placed anywhere in an
arbitrarily large box. Indeed, \(W,A_2,\ldots,A_h\) form a basis, and
translating the whole box far enough in direction \(W\) makes the
coefficient \(a\) nonnegative for every \(b\). For product priors the
posterior variances of the coordinates add. Taking finite priors
approaching their scalar minimax risks and increasing the side length
of the box gives the lower bound
\[
 \lambda^{-1}
 \{\|P_hY\|^2+\langle Y,e'\rangle^2 r((1-\zeta)c\ell_H(\lambda))\}.
\]
Letting \(\zeta\downarrow0\) and taking the supremum over \(\lambda\)
proves equality in Theorem~\paperref{thm:critical-value}. The supremum can be taken on
\([1/2,3/2]\), since the profile is bounded by \(Q\) and exceeds
\(0.55\) at \(0.8\). Monotonicity, continuity and the limits in \(c\) follow from
the corresponding properties of \(r\) on this compact intensity interval.
For \(0<L<\infty\), \(r(L)>0\) by a two-point prior and \(r(L)<1\)
by linear shrinkage. Evaluating at a maximizer of \(V_h\) gives
\(C_H(c)>K_h\). Evaluating at a maximizer of the critical profile gives
\(C_H(c)<K_H\). This proves \papereqref{eq:critical}.

\subsection{Numerical value at unit critical tolerance}
For an interval of length \(2a\), shift its center to zero. Linear
shrinkage gives \(r(2a)\leq a^2/(1+a^2)\). The equal prior on
\(\{-a,a\}\) has posterior mean \(a\tanh(aX)\). Integrating its
posterior variance against the mixture density gives the lower bound
\[
 r(2a)\ \geq\ a^2e^{-a^2/2}\E[1/\cosh(aZ)]
 \ \geq\ a^2 e^{-a^2/2}/\sqrt{1+a^2},\qquad Z\sim N(0,1).
\]
The second inequality uses \(\log\cosh y\le y^2/2\).
In fact, for \(a^2\le1/3\) the displayed Bayes risk equals \(r(2a)\).
To check this directly, write \(\delta(x)=a\tanh(ax)\) and
\(R(t)=\E(\delta(t+Z)-t)^2\) for \(|t|\le a\). Then
\[
 R''(t)=2\E\{(\delta'-1)^2+(\delta-t)\delta''\}
 \ge 2\{(1-a^2)^2-4a^4\}\ge0,
\]
using \(0\le\delta'\le a^2\) and \(|\delta''|\le2a^3\). The risk is even and convex, so its maximum is the common risk at the
two endpoints, which equals the Bayes risk under the equal two-point prior. At
\(H=2,c=1\), \(a^2=\ell_2(u)^2/4<u/8\le3/16\) on the maximizing
interval. Thus the hyperbolic tangent gives the optimal scalar
correction there.
For \(0\le x=a^2\le2\), convexity of \(e^{-x/2}\) and
\((1+x)^{-1/2}\) gives \(x e^{-x/2}/\sqrt{1+x}\ge x(1-x/2)^2\).
For \(H=2,c=1\), put \(z=\beta(u)^2/4\) and
\(\Delta=V_2(u)-V_1(u)\), so \(a^2=z/\Delta\). The critical profile
\(F(u)=V_1(u)+\Delta r(2a)\) on \([1/2,3/2]\) is bracketed by
\[
 V_1(u)+z\{1-z/(2\Delta)\}^2\ \le F(u)\le\
 V_1(u)+\frac{\Delta z}{\Delta+z}.
\]
The lower expression at \(u=0.804\) exceeds \(0.570811631790\).
For the upper expression, \(\Delta z/(\Delta+z)\) increases in both arguments.
On each interval use the positive exponential sums bounding \(V_1,V_2\) in
Section~\ref{sec:bands-proof} to bound \(\Delta\) and \(\beta\).
Bisect any interval whose upper bound reaches \(0.5708125\). With
outward rounding at 50 decimal digits, the largest upper bound among the
accepted intervals is at most \(0.570812499937\). The bound by \(Q\) excludes a larger maximum outside \([1/2,3/2]\). These bounds certify the
stated rounding of \(C_2(1)\).

\subsection{What the distinct count loses at the first threshold}\label{sec:distinct-critical-proof}

\begin{proof}[Proof of Proposition~\paperref{prop:distinct-critical}]
Fix \(u>0\), write \(s=e^{-u}\), \(d(v)=(1-e^{-v})/v\), and set
\(c_n=\sqrt n\,\varepsilon_n^2\to c\in(0,\infty)\). We construct two populations
with the same local mean shift \(z\) in the distinct count. For \(b=0\) use a uniform
population. For \(b=1\) give half the species probability \((1+\varepsilon_n)/m\)
and half probability \((1-\varepsilon_n)/m\). In both cases \(m\) is even.

Put \(A=D_n/n\), \(v=n/m\) and \(H=M-(1-vA)\). Uniformly for \(v\) in a compact
neighborhood of \(u\),
\begin{align*}
 \E A &= d(v)-\tfrac12 v e^{-v}b\varepsilon_n^2+O(\varepsilon_n^4+n^{-1}),\\
 \E H &= -v e^{-v}b\varepsilon_n^2+O(\varepsilon_n^4+n^{-1}),\qquad
 \Var H=O(\varepsilon_n^2/n).
\end{align*}
Indeed, the two empty-cell probabilities are \(e^{-v(1\pm b\varepsilon_n)}+O(n^{-1})\).
Their average gives \(1-v\E A\), and half their difference multiplied by \(b\varepsilon_n\)
gives \(\E H\) when the positive sign is taken first. The variance bound is the
replacement bound in the proof of Proposition~\paperref{prop:shrinking}.

For each fixed \(z\in\mathbb R\) and \(b\in\{0,1\}\), choose the support size so that
\[
 v=u+\frac{z+us\,b c_n/2}{d'(u)\sqrt n}+O(n^{-1}).
\]
This is possible since \(d'(u)<0\) and rounding \(m\) to the nearest even integer
changes \(v\) by \(O(n^{-1})\). Both populations belong to \(\U_{\varepsilon_n}\).
The expansion for \(\E A\) gives \(\sqrt n(\E A-d(u))\to z\). Applying
\eqref{eq:condition-cov} to the occupied-cell indicator gives
\[
 \Var(D_n)/n\ \longrightarrow\ \sigma^2=\{s-(1+u)s^2\}/u>0.
\]
In fact, for any finite set of \((z,b)\), the law of \(D_n\) is within \(o(1)\) in
total variation of the law of \(nd(u)+\sqrt n X\) rounded to the nearest integer,
where \(X\sim N(z,\sigma^2)\). By the lattice local limit theorem
\citep[Theorem~2.1]{HJ}, the point probabilities differ from these normal bin
probabilities by \(o(n^{-1/2})\) uniformly within any fixed number of standard deviations
of the center. This uses the mean and variance limits above. Summing over those
integers and then increasing the window controls the tails by Chebyshev's inequality.
The rounding rule is the same for every \(z,b\).

The two populations still have different targets. Subtract the observable \(1-uA\)
and put \(a=-d(u)/d'(u)\). Since \(A\to d(u)\) in \(L^2\), the bounds on \(H\)
give, at each \((z,b)\),
\[
 \sqrt n\{M-(1-uA)\}=\sqrt n H-\sqrt n(v-u)A
 \ \longrightarrow\ a z+c\beta_2(u)b\quad\text{in }L^2.
\]
Here \(a=u(1-s)/[1-(1+u)s]\) is the mean of \(j\) under weights proportional to
\(u^j/j!\) on \(j\ge2\). Hence \(\beta_2(u)=us(a/2-1)>0\) agrees with the
bias coefficient in the paper, and \(a^2\sigma^2=V_1(u)\).

Take a finite prior \(\pi\) on \(z\) and, independently, equal prior probabilities
on \(b=0,1\). Replacing the centered, scaled target by its limit changes the optimal
root mean squared error under this prior by \(o(1)\), by the triangle inequality.
For the finite set of limiting target values, actions can be clipped to their range.
The total variation approximation therefore changes the optimal Bayes risk by \(o(1)\).
Observing \(X\) itself gives at least as much information as observing its rounding
after rescaling. With \(X\) observed, \(b\) retains its independent prior, so the Bayes
risk for \(a z+c\beta_2(u)b\) is
\[
 a^2\,\E_\pi\Var(z\mid X)+c^2\beta_2(u)^2/4 .
\]
On \(z\in[-B,B]\), the Bayes risks of finite priors can approach the normal minimax risk
\(\sigma^2 r(2B/\sigma)\) for estimating \(z\), by the finite-grid argument at the
start of this section. As \(B\to\infty\) this tends to \(\sigma^2\).
The minimax risk dominates each of these Bayes lower bounds. Taking the supremum
over \(u\) proves the first inequality.

For strictness, write \(\Delta=V_2(u)-V_1(u)\). The identities in Section~\ref{sec:critical-upper} give \(\Delta\ell_2(u)^2=\beta_2(u)^2\).
For \(L>0\), linear shrinkage toward the interval midpoint gives
\(r(L)\le L^2/(4+L^2)<L^2/4\). At a maximizer of the full-data profile,
\(\ell_2(u)>0\), so substituting \(L=c\ell_2(u)\) gives the strict comparison.
At \(c=1\), evaluating \(V_1(u)+\beta_2(u)^2/4\) at \(u=0.804\) using
outward-rounded bounds for the positive exponential sums gives a lower bound greater
than \(0.57083044\). The preceding subsection gives \(C_2(1)<0.5708125\).
\end{proof}

\section{The gain from knowing the support size}\label{sec:supp-known}

There is a direct interpretation of the second term in
\papereqref{eq:profile-constants}. If the number of species is supplied, the
number of zero counts is observed as \(m-D_n\). The direction \(W\)
can then be removed from both bounds. The known-size profile is
\[
 V_h^S(u)=\frac{e^{-2u}}u\sum_{j=2}^h j^2\frac{u^j}{j!},
 \qquad K_h^S=\sup_{u>0}V_h^S(u).
\]

\begin{proof}[Proof of Corollary~\paperref{cor:known-bands}]
For \(h\geq2\), project onto \(\operatorname{span}\{A_2,\ldots,A_h\}\)
in place of \(\mathcal H_h\). The squared norm of the projection of \(Y\), divided by \(\lambda\), is the
displayed sum at \(u=\lambda\). For the upper bound, replace \(\widehat\lambda\) by \(\tau=n/m\) in \eqref{eq:attainer-bands} and add \((m-D_n)b_{\tau,h}(0)\) to the sum over seen species, using \(b_{\tau,h}\) from the new projection. The expectation still vanishes to
order \(h\) in \eqref{eq:flat-moments}. Choose a compact interval
outside which \(Q<1/e\). Set the smooth cutoff to one on it and to zero
off a larger compact interval. As \(K_h^S\geq K_2^S=1/e\), the compact
and endpoint variance arguments give the upper bound. For \(h=1\) use
Proposition~\paperref{prop:shrinking}. In both cases condition on the sample
size at Poisson exposure.

For the lower bound take the same \(N\) known positive cells in every
alternative. Use all states \(\lambda(1+\ell\delta)\),
\(-h\leq\ell\leq h\), with equal baseline weights and
\(\delta=\min\{\varepsilon_q/(4h),(\log q)^{-2}\}\). The mean is
\(\lambda\). The ratio of largest to smallest intensity is at most
\((1+h\delta)/(1-h\delta)\leq1+\varepsilon_q\), so every normalized law
is admissible. Use the contrasts \(A_{j,\delta}\), \(2\leq j\leq h\),
with the same weight windows as above. The transfer \eqref{eq:random-transfer}
supplies the known list of \(N\) cells to the estimator. This proves the
lower bound whenever \(\sqrt q\,\varepsilon_q^h\to\infty\), even with
the list disclosed. The tail term in \papereqref{eq:profile-constants}, which is absent from the known-size profile, is positive at every interior intensity, giving the strict comparison.
Finally the sums increase pointwise to \(Q(u)\), so \(K_h^S\uparrow K\).
The conclusion for \(\varepsilon_q=q^{-o(1)}\to0\) follows by taking \(h\) arbitrarily large.

At a critical scale retain the same projections for both raw estimates
in \eqref{eq:two-observables} and evaluate the intensity at \(n/m\).
For \(h=1\) the lower-degree estimate on the compact interval is exactly
\(1-D_n/m\). The moment correction and joint normal limit follow as
before, now with \(v=A_H\) and \(\|v\|^2=H!/\lambda^H\), giving
\(\ell_H^S(u)=2^{2-H}u^{(H-1)/2}/\sqrt{H!}\). For the weight \(w\), choose the compact
interval so that both tails of \(Q\) are below the positive value of
the critical profile at \(u=1\). For the lower bound in
Section~\ref{sec:critical-value}, set the zero-state probability to
zero and disclose all \(N\) labels. The remaining contrasts give the
full Gaussian coordinates along \(A_2,\ldots,A_h\) and the bounded
coordinate along \(A_H\). The same product priors prove equality.
\end{proof}

\begin{proof}[Proof of Proposition~\paperref{prop:shrinking}]
Put \(\lambda=n/m\) and \(\eta_i=mp_i-1\) on the support.
The estimation error, up to sign, is
\[
 H=M-(1-D_n/m)=\frac{1}{m}\sum_i\eta_i\ind_{\{C_i=0\}} .
\]
Since \(\sum_i\eta_i=0\), we may subtract \((1-1/m)^n\) from every
zero-count probability in \(\E H\). The mean value theorem applied to
\((1-p)^n\), using \(p_i\geq1/(2m)\), gives
\[
 |\E H|\leq\lambda\varepsilon^2 e^{-(n-1)/(2m)}.
\]
Replace one draw by an independent copy, and let \(H'\) be the resulting
value of \(H\). Only the old and new labels can change zero-count status. Their contributions to \(|H-H'|\) are
bounded by \(\varepsilon/m\) each, and a label contributes only when
absent from the other \(n-1\) draws. Each label has this property with
probability at most \(e^{-(n-1)/(2m)}\). Squaring the sum of the two bounds
and applying the Efron--Stein inequality gives
\(\Var(H)\leq2n(\varepsilon/m)^2 e^{-(n-1)/(2m)}\).
Now \((n-1)/(2m)\geq\lambda/4\) and
\(\sup_{\lambda\geq0}\lambda^2e^{-\lambda/4}<\infty\).
Combining variance and squared bias proves the claim uniformly in \(m\).
\end{proof}
\else
  \documentclass[aos]{imsart}
\fi
\usepackage{amsmath,amssymb,amsthm,booktabs}
\usepackage[authoryear,round]{natbib}
\usepackage[hyphens]{url}
\usepackage[hidelinks]{hyperref}
\bibliographystyle{spr-ims-nameyear}

\makeatletter
\newcommand{\codepkg}{part of the code package of this paper}
\ifdefined%
  \clearpage
  \specialsection*{Supplementary material}
  \setcounter{section}{0}%
  \renewcommand{\theHsection}{S\arabic{section}}%

\renewcommand{\codepkg}{available from the authors on request}
\renewcommand{\journal@name}{preprint}
\setpkgattr{copyright}{text}{\textit{\journal@name}}
\fi
\newcommand{\noheadingperiod}{\let\aftersec@dot\@empty}
\makeatother

\theoremstyle{plain}
\newtheorem{theorem}{Theorem}[section]
\newtheorem{proposition}[theorem]{Proposition}
\newtheorem{corollary}[theorem]{Corollary}
\numberwithin{equation}{section}
\newcommand{\E}{\mathbb E}
\newcommand{\ind}{\mathbf 1}
\newcommand{\U}{\mathcal U}
\DeclareMathOperator{\Pois}{Pois}
\DeclareMathOperator{\Var}{Var}

\usepackage{graphicx}
\newcommand{\suppref}[2]{\ifdefined%
  \clearpage
  \specialsection*{Supplementary material}
  \setcounter{section}{0}%
  \renewcommand{\theHsection}{S\arabic{section}}%
\ref{#1}\else#2\fi}

\begin{document}
\begin{frontmatter}
\title{Minimax Missing-Mass Estimation Beyond Uniformity}
\runtitle{Minimax Missing-Mass Estimation Beyond Uniformity}
\begin{aug}
\author[A]{\fnms{Jinran}~\snm{Yi}\ead[label=e1]{jinran-yi@g.ecc.u-tokyo.ac.jp}}
\author[B]{\fnms{Lei}~\snm{You}\ead[label=e2]{leyo@mmmi.sdu.dk}}
\address[A]{Department of Computer Science, Graduate School of Information Science and Technology, The University of Tokyo\printead[presep={,\ }]{e1}}
\address[B]{The Maersk Mc-Kinney Moller Institute, University of Southern Denmark\printead[presep={,\ }]{e2}}
\end{aug}
\runauthor{J. Yi and L. You}

\begin{abstract}
The missing mass is the conditional probability that the next draw reveals a species absent
from the sample. For \(n\) independent draws from a uniform law of unknown support size,
the minimax mean squared error is known to be asymptotic to \(K_1/n\), with \(K_1\approx0.570077\).
We prove that over all discrete laws the minimax risk is \((K+o(1))/n\), with
\(K\approx0.608037\), and that the Good--Turing estimator attains it to first order.
Every fixed positive relative tolerance around equal probabilities gives this same minimax
constant, even when the species list is known. With unknown support size and a shrinking
relative tolerance \(\varepsilon_n\), the uniform-model constant \(K_1\) is recovered
precisely when \(\varepsilon_n=o(n^{-1/4})\). At fixed sample size, the minimax risk
using only the number of distinct species has order \(n^{-1}+\varepsilon_n^4\) and matches
the full-data risk to first order on exactly this range. With the full counts, the \(j\)th
moment (\(j\ge2\)) of the departures from uniformity enters the leading risk when \(\varepsilon_n\) is of order \(n^{-1/(2j)}\).
At each threshold the additional risk is determined by estimating a bounded mean from
one normal observation. The same full-data constants hold at known Poisson exposure.
\end{abstract}
\begin{keyword}[class=MSC]
\kwdgroup[type=primary]{\kwd{62G05}
\kwd{62C20}}
\kwdgroup[type=secondary]{\kwd{60C05}}
\end{keyword}

\begin{keyword}
\kwd{missing mass}
\kwd{minimax risk}
\kwd{discovery probability}
\kwd{occupancy counts}
\kwd{bounded normal mean}
\end{keyword}
\end{frontmatter}

\section{Introduction}\label{sec:intro}

A survey takes \(n\) independent draws from an unknown population. Given the sample, the
probability that the next draw reveals a new species is the total mass of the species still
unseen, the \emph{missing mass}. Good--Turing estimates
it by the number of species seen exactly once divided by \(n\) \citep{Good}. Does this rule
minimize the worst-case mean squared error to first order?

\citet{RTS} established the \(1/n\) minimax rate for this problem. \citet{ABKS} showed
that the worst-case risk of Good--Turing is asymptotic to \(K/n\), with \(K\approx0.608037\).
They also determined the minimax risk when the species are equally likely but their number
is unknown. Its leading constant, \(K_1\approx0.570077\), gives a lower bound for the
unrestricted problem. On page~6 of their extended manuscript they conjectured that \(K_1\)
is the unrestricted minimax constant.

The unrestricted constant is \(K\) (Theorem~\ref{thm:main}). To see where the lower
bound comes from, give the statistician the list of all \(m\) species, allowing \(m\) to
grow with \(n\). Under equal probabilities a sample containing \(D_n\) distinct species
has missing mass \(1-D_n/m\), which is then known exactly. Now allow each species
probability to lie between \(0.99/m\) and \(1.01/m\). The minimax risk over these
populations is already asymptotic to \(K/n\). The same lower bound holds for any smaller
fixed positive tolerance.

\begin{figure}[tb]
\centering
\includegraphics[width=\textwidth]{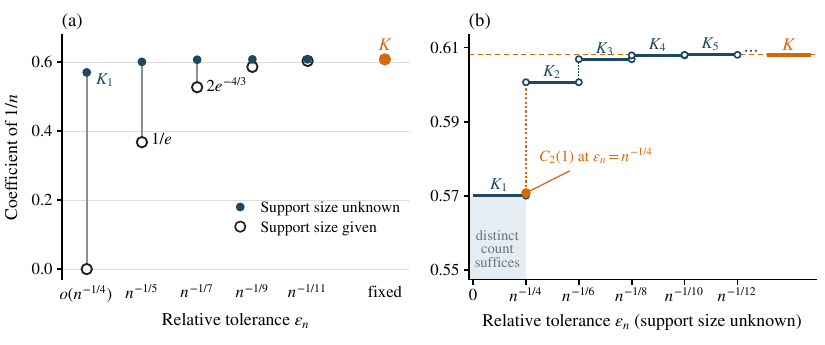}
\caption{Limit of \(n\) times the minimax mean squared error using all the counts.
(a)~One tolerance from each of the first five bands of Theorem~\ref{thm:bands}, and a fixed tolerance.
When \(\varepsilon_n=o(n^{-1/4})\), knowing the number of species reduces the limit from
\(K_1\) to zero. At every fixed positive tolerance both limits equal \(K\)
(Theorem~\ref{thm:main} and Corollary~\ref{cor:known-bands}).
(b)~With the support size unknown, the limit is \(K_1\) for \(\varepsilon_n=o(n^{-1/4})\),
\(C_2(1)\) at \(\varepsilon_n=n^{-1/4}\), and \(K_h\) between the thresholds \(n^{-1/(2h)}\)
and \(n^{-1/(2h+2)}\) for \(h\ge2\) (Theorems~\ref{thm:bands} and~\ref{thm:critical-value});
the horizontal axis is not to scale. For \(\varepsilon_n=o(n^{-1/4})\) the distinct count suffices
(Proposition~\ref{prop:distinct-risk}). The same constants hold at Poisson exposure.}
\label{fig:support-risk}
\end{figure}

How fast must the tolerance shrink to recover the uniform-model risk? Suppose each positive
species probability \(p_x\) satisfies \(|mp_x-1|\leq\varepsilon_n\), where \(\varepsilon_n\to0\).
For unknown \(m\), the leading constant returns to \(K_1\) precisely when
\(\varepsilon_n=o(n^{-1/4})\). In this range \(n\) and \(D_n\) suffice to attain the
full-data risk to first order. At \(\varepsilon_n=n^{-1/5}\), the minimax risk based on
\(D_n\) alone has order \(n^{-4/5}\). With all counts the coefficient of \(1/n\) is
\(K_2\approx0.60063\) for unknown \(m\) and \(1/e\) for known \(m\) (Figure~\ref{fig:support-risk}).

Put \(\eta_x=mp_x-1\) for the deviations. Their average over the species is zero.
When \(m\) is of order \(n\), changing their second moment by order
\(\varepsilon_n^2\) can change the expected frequency counts by order \(n\varepsilon_n^2\).
The counts fluctuate on the \(\sqrt n\) scale. More generally the \(j\)th moment contributes
at order \(n\varepsilon_n^j\) once the lower moments are accounted for. A fixed positive
tolerance allows us to vary moments through any fixed order once \(n\) is large enough.
The resulting lower bounds increase to \(K\). For shrinking tolerances we construct
estimators that match the lower bounds at each scale. When \(n\varepsilon_n^j\) is of
order \(\sqrt n\), a bounded normal-mean problem determines the additional risk.

\section{Sampling models, unrestricted risk and the distinct count}\label{sec:records}

Let \(p=(p_x)_{x\in\mathbb N}\) be a probability law, \(S(p)=\{x:p_x>0\}\) its support, and
\(m=|S(p)|\) when the support is finite. Given counts \(C_x\) from \(n\) independent draws, put
\[
 D_n=\#\{x:C_x>0\},\qquad \Phi_j=\#\{x:C_x=j\}\quad(j\ge1),\qquad
 M=\sum_x p_x\ind_{\{C_x=0\}} .
\]
The target \(M\) is the conditional probability of a discovery given this sample. At known Poisson exposure \(t\), the counts are
independent with \(C_x\sim\Pois(tp_x)\). Write \(Z=\sum_x C_x\) for the observed total
and \(D_Z=\#\{x:C_x>0\}\) for the number of distinct species. As at fixed sample size, \(M\) is the total probability of the species with \(C_x=0\). Write \(q=n\) or \(q=t\) in statements common to the two experiments.

For \(0\le\varepsilon<1\), put
\[
 \U_\varepsilon=\{p:m<\infty,\ |mp_x-1|\le\varepsilon\text{ for every }x\in S(p)\},
 \qquad
 \mathcal R_q(\varepsilon)=\inf_T\sup_{p\in\U_\varepsilon}\E_p(T-M)^2 .
\]
There is no bound on \(m\). The rule may use the stated tolerance. We write
\(\mathcal R_q^S(\varepsilon)\) when the list \(S(p)\) is also supplied, and
\(\mathcal R_q^{\rm all}\) for the unrestricted risk on a countable alphabet with unknown support.
All the infima allow arbitrary estimators. Given the counts, the sample order has a law independent
of \(p\), so conditioning on the counts can only reduce squared error.

\subsection{The unrestricted minimax constant}

The risk of the Good--Turing estimator can approach its worst-case value to first order along uniform laws even though another estimator
does better when uniformity is guaranteed. \citet{Painsky} constructed alternatives to
Good--Turing by minimizing risk bounds, with and without an alphabet-size constraint.
To establish optimality in the unrestricted problem we need a lower bound that applies
to every estimator. For \(u>0\) put
\[
 Q(u)=(1+u)e^{-u}-e^{-2u},\qquad
 K=\max_{u>0} Q(u)=u_*/2+u_*^2/4,\qquad u_*e^{u_*}=2.
\]

\begin{theorem}[Unrestricted risk and fixed relative tolerance]\label{thm:main}
For every fixed \(0<\varepsilon<1\), in both sampling experiments,
\[
 \lim_{q\to\infty}q\mathcal R_q^S(\varepsilon)
 =\lim_{q\to\infty}q\mathcal R_q(\varepsilon)
 =\lim_{q\to\infty}q\mathcal R_q^{\rm all}=K=0.6080367865\ldots .
\]
At fixed size, \(\Phi_1/n\) attains the limit. At exposure \(t>0\),
\((\Phi_1-e^{-u_*}(Z-t))/t\) has worst-case risk at most \(K/t\).
\end{theorem}

For the upper bound at fixed size, \citet{ABKS} give the leading worst-case risk of
\(\Phi_1/n\) as \(\max_{0<v<1} v(1-v-\log v)/n\). Substituting \(v=e^{-u}\) gives \(K/n\).
At each fixed \(n\), infinite support does not increase the worst-case risk: merging the labels outside
\(\{1,\ldots,L\}\), of total mass \(r_L\), into one cell changes neither \(\Phi_1\) nor the
missing mass unless a draw falls among them, so the two risks differ by at most \(nr_L\to0\).
At Poisson exposure the total fluctuates. Set \(a=e^{-u_*}=u_*/2\).
For a cell of mean \(u=tp_x\), the residual \(Y=\ind_{\{C_x=1\}}-u\ind_{\{C_x=0\}}\) has
mean zero, variance \(u(1+u)e^{-u}\) and covariance \(ue^{-u}\) with \(C_x\). Independence gives
\[
 t\,\E_p\big\{(\Phi_1-a(Z-t))/t-M\big\}^2
  =a^2+\sum_xp_x(1+tp_x-2a)e^{-tp_x}\le a^2+e^{-2a}=K,
\]
since \(u\mapsto(1+u-2a)e^{-u}\) is maximized at \(2a\). For the lower bound,
Corollary~\ref{cor:known-bands} below yields \(q\mathcal R_q^S(1/\log q)\to K\).
For every fixed \(0<\varepsilon<1\), the class \(\U_\varepsilon\) eventually contains
\(\U_{1/\log q}\), and withholding the species list can only increase the risk. This proves all three limits.

\subsection{Estimation from the distinct count}

If \(m\) is unknown, a repeat can be evidence for fewer species or for unequal
probabilities. Consider \(10{,}000\) draws. In one population there are \(10{,}000\) species,
half with probability \(1.2/10{,}000\) and half with probability \(0.8/10{,}000\). In a
second population there are \(9{,}726\) equally likely species. The expected numbers of
distinct species are \(6{,}247.56\) and \(6{,}247.58\), respectively. The corresponding expected missing masses are \(0.36043\) and \(0.35764\). These values follow
by summing \(1-(1-p_x)^n\) and \(p_x(1-p_x)^n\), respectively, over the species.

\citet{Esty} compared Good's estimator of sample coverage (one minus the missing mass)
with the best estimator under equal species probabilities. In the uniform model with
unknown \(m\), the fraction \(D_n/n\) estimates \(d(u)=(1-e^{-u})/u\),
where \(u=n/m\) is the mean count per species. The map \(d\) decreases from one to zero.
Thus \(G(D_n/n)\), where \(G(a)=\exp\{-d^{-1}(a)\}\), estimates \(e^{-u}\), the
leading-order value of the missing mass. Set \(G(0)=0\), \(G(1)=1\). At known Poisson exposure the estimator is \(G(D_Z/Z)\) for \(Z>0\) and one for \(Z=0\). Let \(K_1\) be the sharp uniform-model coefficient with unknown \(m\).
Formula~\eqref{eq:profile-constants} below gives \(K_1\approx0.570077\).

\begin{proposition}[Risk from the distinct count alone]\label{prop:distinct-risk}
Let \(\mathcal R_q^D(\varepsilon)\) denote the minimax risk from \(D_n\) at fixed size, or
from \((Z,D_Z)\) at known exposure, with unknown support. For \(\varepsilon_q\to0\),
\[
 \mathcal R_q^D(\varepsilon_q)\asymp q^{-1}+\varepsilon_q^4 .
\]
If \(\varepsilon_q=o(q^{-1/4})\), the rule \(G\) above has worst-case risk
\((K_1+o(1))/q\), also the sharp risk with all the counts.
\end{proposition}

To turn the two-population example into a lower bound, take \(m\) even
and within one of \(n\), and give half the species probabilities \((1+\varepsilon_n)/m\) and half
\((1-\varepsilon_n)/m\). Choose the size of a uniform population so that its expected \(D_n\)
matches that of the first to within \(O(1)\). Both counts have variance asymptotic to
\(n(e^{-1}-2e^{-2})\). The lattice local limit theorem of \citet{HJ} implies that their laws
approach each other in total variation. Yet the expected missing masses differ by
\[
 \frac{3-e}{2e(e-2)}\,\varepsilon_n^2+O(\varepsilon_n^4+n^{-1}).
\]
Under either law, the missing mass has standard deviation \(O(n^{-1/2})\). When
\(\sqrt n\,\varepsilon_n^2\to\infty\), an estimator whose root mean squared error were
\(o(\varepsilon_n^2)\) at both laws could distinguish the populations. The count \(D_n\) cannot
do so. The supplement gives the matching upper bound and the argument conditional on the Poisson total.
At \(\varepsilon_n=n^{-1/4}\) the distinct count and the full counts both give minimax risk of order \(1/n\).
Proposition~\ref{prop:distinct-critical} compares their leading constants at fixed sample size.

A related fourth-root scale occurs in testing uniformity on a specified alphabet. At fixed error
probability, total variation separation \(\delta\) requires order \(\sqrt m/\delta^2\) observations,
giving \(\delta\asymp n^{-1/4}\) for \(m\asymp n\) \citep{DGPP}. In the present problem the constraint bounds each relative departure from uniformity and the loss is squared error for the conditional discovery probability.

\section{The moments that affect the risk}\label{sec:bands}

The two populations differ in the second moment of their deviations. When the tolerance decays more slowly, a third moment, then a fourth, can affect the risk. Which moments matter depends
on how their effect on the counts compares with sampling noise. To state the result let \(u\)
denote a possible mean count per species and write \(a_j=u^j/j!\). For an integer \(h\ge1\) set
\begin{equation}\label{eq:profile-constants}
 V_h(u)=\frac{e^{-2u}}{u}\left\{
    \sum_{j=2}^{h}j^2a_j+
    \frac{(\sum_{j>h}j a_j)^2}{\sum_{j>h}a_j}\right\},
 \qquad K_h=\sup_{u>0}V_h(u).
\end{equation}
The first sum is empty at \(h=1\). The second term is the price at intensity \(u\) of having to
infer how many species are absent from the sample. In particular,
\(V_1(u)=ue^{-u}(1-e^{-u})^2/[1-(1+u)e^{-u}]\), the uniform-model profile of \citet{ABKS}.

\begin{theorem}[Risk between successive moment scales]\label{thm:bands}
Suppose \(\varepsilon_q\to0\) and the support size is unknown.
In both sampling experiments, for each fixed integer \(h\ge1\),
\begin{align}
 \sqrt q\,\varepsilon_q^{h+1}\to0
 &\quad\Longrightarrow\quad
 \limsup_{q\to\infty}q\mathcal R_q(\varepsilon_q)\le K_h, \label{eq:band-upper}\\
 \sqrt q\,\varepsilon_q^h\to\infty
 &\quad\Longrightarrow\quad
 \liminf_{q\to\infty}q\mathcal R_q(\varepsilon_q)\ge K_h. \label{eq:band-lower}
\end{align}
The lower bound \(K_1\) holds for every tolerance, including zero.
The constants satisfy \(K_1<K_2<\cdots<K_h<\cdots\uparrow K\).
\end{theorem}

\begin{table}[tb]
\centering\small
\caption{Risk with full counts and with the distinct count when the support size is unknown. The middle column
gives the limiting coefficient of \(1/q\) with all counts, rounded to six decimal places in the
critical row and five elsewhere. The last column gives the \emph{order} of the minimax mean squared error using the distinct count and the total number of draws.}\label{tab:bands}
\begin{tabular}{@{}lcc@{}}
\toprule
Tolerance & Full counts, \( \lim q\mathcal R_q \) & Distinct count, \(\mathcal R_q^D\)\\
\midrule
\(o(q^{-1/4})\) & \(K_1\approx0.57008\) & \(q^{-1}\)\\
\(q^{-1/4}\) & \(C_2(1)\approx0.570812\) & \(q^{-1}\)\\
\(q^{-\alpha},\ 1/6<\alpha<1/4\) & \(K_2\approx0.60063\) & \(q^{-4\alpha}\)\\
\(q^{-\alpha},\ 1/8<\alpha<1/6\) & \(K_3\approx0.60684\) & \(q^{-4\alpha}\)\\
\(q^{-\alpha},\ 1/10<\alpha<1/8\) & \(K_4\approx0.60788\) & \(q^{-4\alpha}\)\\
\(q^{-\alpha},\ 1/12<\alpha<1/10\) & \(K_5\approx0.60802\) & \(q^{-4\alpha}\)\\
\(1/\log q\) & \(K\approx0.60804\) & \((\log q)^{-4}\)\\
\bottomrule
\end{tabular}
\end{table}

When \(q^{-1/(2h)}\ll\varepsilon_q\ll q^{-1/(2h+2)}\), the two bounds agree.
Table~\ref{tab:bands} shows how the first few \(K_h\) approach \(K\) as higher moments enter the risk. For sequences that need
not follow a power law, the endpoints admit a simple characterization.

\begin{corollary}[When near uniformity improves the risk]\label{cor:endpoints}
For shrinking tolerances, \(q\mathcal R_q(\varepsilon_q)\to K_1\) if and only if
\(\varepsilon_q=o(q^{-1/4})\). Furthermore, \(\limsup_q q\mathcal R_q(\varepsilon_q)<K\)
if and only if \(\varepsilon_q=O(q^{-\alpha})\) for some \(\alpha>0\).
If \(\varepsilon_q=q^{-o(1)}\to0\), the limit is \(K\).
\end{corollary}

For the first assertion, along a subsequence with \(\sqrt q\,\varepsilon_q^2\ge c>0\) we have \(\U_{\sqrt c\,q^{-1/4}}\subseteq\U_{\varepsilon_q}\), and on the smaller class Theorem~\ref{thm:critical-value} gives a
coefficient strictly above \(K_1\). For the second, any polynomial bound permits a finite
\(h\) in \eqref{eq:band-upper}. In the absence of such a bound take a subsequence with
\(\log(1/\varepsilon_q)/\log q\to0\). On that subsequence \eqref{eq:band-lower} applies for
every fixed \(h\), while Theorem~\ref{thm:main} bounds the unrestricted risk from above.
The same reasoning applies along the full sequence in the last assertion.

\subsection{An estimator based on repeat counts}\label{sec:estimator}

To see why the coefficient in \eqref{eq:profile-constants} is attainable, start with the
singleton estimator \(\Phi_1/n\). We seek a correction computable from the observed counts
whose expectation under small departures from uniformity vanishes through order \(h\).
It must assign zero to unseen species, since their number is unknown.

For \(X\sim\Pois(u)\), use the inner product \(\langle f,g\rangle=\E[f(X)g(X)]\) and put
\[
 L_v(x)=e^{-v}(1+v/u)^x,\quad
 A_j(x)=\left.\partial_v^jL_v(x)\right|_{v=0},\quad
 W(x)=e^u\ind_{\{x=0\}}-1+(x-u).
\]
For \(v\ge-u\), \(L_v\) is the likelihood ratio for changing the cell mean from \(u\) to \(u+v\).
The functions \(A_j\) measure successive changes in the count probabilities.
The direction \(W\) comes from allowing a candidate species to be absent from the population
while keeping the mean count fixed. Write \(P_h\) for the orthogonal projection onto
\(\operatorname{span}\{W,A_2,\ldots,A_h\}\), with just \(W\) for \(h=1\), and set
\[
 Y(x)=\ind_{\{x=1\}}-u\ind_{\{x=0\}},\qquad
 b_{u,h}(x)=Y(x)-e^{-u}(x-u)-(P_hY)(x).
\]
To implement the rule, let \(\widehat u=d^{-1}(D_n/n)\), with \(d^{-1}(1)=0\), and take a smooth weight \(w\)
equal to one on \([1/2,3/2]\), zero outside \([1/4,2]\), with \(0\le w\le1\). Use
\begin{equation}\label{eq:rule-main}
 \widehat M_h=\frac{\Phi_1}{n}-
    \frac{w(\widehat u)}n\sum_{x:C_x>0} b_{\widehat u,h}(C_x),
\end{equation}
clipped to \([0,1]\), with zero correction wherever \(w=0\). At known exposure replace \(n\)
by the observed total and return one on the empty sample. All ingredients of \(b_{u,h}\) are
computed under a single Poisson law with specified mean \(u\).

The subtraction of \(e^{-u}(x-u)\) removes the fluctuation in the total count.
Orthogonality to \(W\), the constant and the linear score implies \(b_{u,h}(0)=0\).
Orthogonality to \(A_1,\ldots,A_h\) makes the first \(h\) derivatives of \(v\mapsto\E_{\Pois(v)}[b_{u,h}(X)]\) vanish at \(v=u\). On a compact range of intensities the correction at the population value
\(d^{-1}(\E D_n/n)\) has bias \(O(\varepsilon_n^{h+1}+n^{-1})\).
Fitting this value has negligible first-order cost.
The scaled variance of the error \(\widehat M_h-M\) tends to \(\|P_hY\|^2/u=V_h(u)\) where \(w=1\).
Every maximizing intensity lies in \([1/2,3/2]\). Outside it the unrestricted profile
\(Q\) is already below \(K_1\). The supplement gives the multinomial covariance calculation
and controls the tails uniformly even when \(n/m\) tends to zero or infinity.

For the matching lower bound, a zero count can mean that a species of positive probability was missed,
or that the candidate label was absent from the population. We allow both possibilities
by randomizing the support itself. Changes in the probability of absence yield the direction
\(W\). Changes among positive probabilities yield the directions \(A_2,\ldots,A_h\).
Varying these directions gives the lower bound \(\|P_hY\|^2/u\) for the scaled
minimax risk in \eqref{eq:band-lower}. The argument begins in a Poisson mixture.
With an unrestricted mixing law, the singleton count is asymptotically efficient for
estimating the sum of the intensities of the empty cells \citep[Section~2.3]{Zhang}.
In our construction the mixing law limits how far the positive intensities can differ.
We normalize the independent intensities to obtain a probability law, then track how
the realized missing mass changes when draws are added or removed. Section~\suppref{sec:supp-lower}{S2} of the supplement uses this argument to transfer the lower bound to both sampling experiments.

\section{The risk at a moment threshold}\label{sec:boundary}

At \(\varepsilon_q=q^{-1/4}\), the quadratic departure
\(\overline{\eta^2}=m^{-1}\sum_{x\in S(p)}\eta_x^2\) can change the
missing mass by the same order as its estimation error. For example, the deviations may all be zero, or they may be divided equally between \(-\varepsilon_q\) and \(+\varepsilon_q\). The two possibilities have the same mean and different second moments.
The frequency counts give a noisy measurement of the difference. Discarding the measurement ignores its signal. Treating the second moment as known ignores the uncertainty in that signal.

In general let \(H=h+1\ge2\) and \(\sqrt q\,\varepsilon_q^H\to c\in(0,\infty)\).
The rescaled \(j\)th moment \(m^{-1}\sum_{x\in S(p)}(\eta_x/\varepsilon_q)^j\) is the \(j\)th moment of the empirical law of \(\eta_x/\varepsilon_q\) on \([-1,1]\). Along sequences with \(q/m\to u\in(0,\infty)\), the moments of degree
below \(H\) can be consistently estimated, while the \(H\)th moment remains uncertain. For \(L\ge0\), denote by \(r(L)\) the minimax mean squared error for estimating
\(\mu\in[0,L]\) from a single \(N(\mu,1)\) observation, the bounded normal mean problem
studied by \citet{CS}.

\begin{theorem}[Exact risk at the threshold]\label{thm:critical-value}
Under these conditions, in either sampling experiment,
\begin{align*}
 q\mathcal R_q(\varepsilon_q)&\longrightarrow
 C_H(c)=\sup_{u>0}\{V_h(u)+[V_H(u)-V_h(u)]\,r(c\,\ell_H(u))\},\\
 \ell_H(u)&=\frac{2^{2-H}u^{H-1/2}}{H!}
  \left(\frac{H!}{u^H}-\frac{1}{\sum_{j\ge H}u^j/j!}\right)^{1/2}.
\end{align*}
The function \(C_H\) is continuous and nondecreasing. It satisfies
\begin{equation}\label{eq:critical}
 K_h<C_H(c)<K_H\quad(0<c<\infty),\qquad
 C_H(0+)=K_h,\quad C_H(+\infty)=K_H .
\end{equation}
At \(\varepsilon_q=q^{-1/4}\), the coefficient \(C_2(1)\) is \(0.570812\) to six decimal places.
\end{theorem}

The interval length in this result has a statistical meaning. Among laws on \([-1,1]\)
with the same moments through degree \(H-1\), the largest possible difference between
their \(H\)th moments is \(2^{2-H}\). Indeed, subtracting \(2^{1-H}\) times the degree-\(H\)
Chebyshev polynomial from \(x^H\) leaves a polynomial \(p_{<H}\) of lower degree. Two probability measures supported on the extremal points of the Chebyshev polynomial with matching lower moments attain
the entire difference. \citet{WY} used moment matching and polynomial approximation
to estimate support size. Here this difference sets the range of means still compatible
with the lower moments inferred from the frequency counts.

For the upper bound at fixed sample size, let \(T_h,T_H\) be the raw estimates in
\eqref{eq:rule-main} on the interval where the weight is one. The lower moments determine the average of \(p_{<H}\) over \(\eta_x/\varepsilon_n\). Correct \(T_h\) using an estimate of that average and call the result \(\widetilde T_h\) (Sections~S3.2 and~\suppref{sec:critical-upper}{S3.3}). At \(n/m\to u\) in the interior
of this interval, put \(\Delta=V_H(u)-V_h(u)\). Along any subsequence on which the
rescaled \(H\)th moment minus this average converges, the joint limit is
\[
 \sqrt n\big(\widetilde T_h-M,\,T_H-\widetilde T_h\big)
 \ \Longrightarrow\
 \big(-s+\sqrt{V_h(u)}\,Z_1,\ s+\sqrt{\Delta}\,Z_2\big).
\]
The two normals are independent and standard, and \(-s\) is the limit of \(\sqrt n\) times the bias
of \(\widetilde T_h\). The possible values of \(s/\sqrt\Delta\)
lie in a centered interval of length \(c\ell_H(u)\). The second coordinate measures
the bias in the first. Estimating its mean incurs additional risk \(\Delta r(c\ell_H(u))\).
For the lower bound, Section~\suppref{sec:critical-lower}{S3.4} of the supplement builds a Gaussian limit experiment
for the full counts. There the moment-matched laws give a mean interval of length \((1-\zeta)c\ell_H(u)\) for every \(0<\zeta<1\),
while the mean coordinates in \(\operatorname{span}\{W,A_2,\ldots,A_h\}\) vary independently over arbitrarily
large boxes. Letting \(\zeta\downarrow0\) gives the full interval length in the lower bound.

At the first threshold the rescaled second moment lies in \([0,1]\), so the midpoint of
that interval is known without estimating any lower moments. With \(a_j=u^j/j!\), the bias correction is
\[
 \widetilde T_1=T_1+\tfrac12\varepsilon_n^2\beta_2(\widehat u),\qquad
 \beta_2(u)=\frac{ue^{-u}}2\left(\frac{\sum_{j\ge2}j a_j}{\sum_{j\ge2}a_j}-2\right).
\]
At \(\varepsilon_n=n^{-1/4}\) there is also an explicit rule for the remaining normal mean.
At the fitted intensity put \(\Delta=V_2(\widehat u)-V_1(\widehat u)\),
\(a=\ell_2(\widehat u)/2\), and \(X=\sqrt{n/\Delta}\,(T_2-\widetilde T_1)\).
On the intensity interval \([1/2,3/2]\) containing all maximizers, add
\(\sqrt{\Delta/n}\,a\tanh(aX)\) to \(\widetilde T_1\).
Here \(a^2\le 1/3\), so the posterior mean under equal weights at \(-a\) and \(a\)
is minimax. Section~\suppref{sec:critical-value}{S3} of the supplement justifies this last step, extends the rule across
intensities, and certifies the six-decimal value in Theorem~\ref{thm:critical-value}.

What does a survey lose at this boundary if it keeps only \(D_n\)? A change in the number
of species can compensate for the effect of unequal probabilities on the distinct count.
The discovery probabilities still differ. The discrepancy \(T_2-\widetilde T_1\) above
uses the repeat counts to estimate part of that difference.

\begin{proposition}[The distinct count at the first threshold]\label{prop:distinct-critical}
At fixed sample size with unknown support size, suppose
\(\sqrt n\,\varepsilon_n^2\to c\in(0,\infty)\). Then
\[
 \liminf_{n\to\infty} n\mathcal R_n^D(\varepsilon_n)
 \ \ge\ \sup_{u>0}\left\{V_1(u)+\frac{c^2\beta_2(u)^2}{4}\right\}
 \ >\ C_2(c).
\]
At \(\varepsilon_n=n^{-1/4}\), the distinct-count lower bound exceeds \(0.57083044\)
and the full-data coefficient \(C_2(1)\) is less than \(0.5708125\).
\end{proposition}

Thus for any shrinking tolerance at fixed sample size,
\[
 \frac{\mathcal R_n^D(\varepsilon_n)}{\mathcal R_n(\varepsilon_n)}\to1
 \quad\Longleftrightarrow\quad \varepsilon_n=o(n^{-1/4}).
\]
Proposition~\ref{prop:distinct-risk} gives equality to first order below the threshold.
If \(\varepsilon_n\) is not \(o(n^{-1/4})\), there is a subsequence with
\(\sqrt n\,\varepsilon_n^2\to c\in(0,\infty]\). For finite \(c\),
Proposition~\ref{prop:distinct-critical} gives a strict gap. For \(c=\infty\),
the distinct-count risk has order \(\varepsilon_n^4\) and the full-data risk is \(O(n^{-1})\).

\section{Minimax risk with known support size}\label{sec:known}

Knowing the support size \(m\) gives the exact number of zero counts, \(m-D_n\). We can then include the
zero counts when correcting the singleton estimate and remove the direction \(W\).
This identifies the contribution of the unknown support at every tolerance.

\begin{corollary}[Risk with a known support size]\label{cor:known-bands}
In the interior of a band in Theorem~\ref{thm:bands}, with \(m\) given, or with the
entire species list given, the limiting coefficient in either experiment is
\[
 K_h^S=\sup_{u>0}V_h^S(u)<K_h,\qquad
 V_h^S(u)=\frac{e^{-2u}}{u}\sum_{j=2}^h j^2\frac{u^j}{j!}.
\]
For \(h=1\) this holds throughout \(\varepsilon_q=o(q^{-1/4})\), with \(K_1^S=0\).
At a critical scale the formula of Theorem~\ref{thm:critical-value} holds with \(V_j^S\)
in place of \(V_j\) and \(2^{2-H}u^{(H-1)/2}/\sqrt{H!}\) in place of \(\ell_H(u)\).
For \(\varepsilon_q=q^{-o(1)}\to0\), the limiting coefficient is \(K\).
\end{corollary}

For the tolerances \(n^{-1/5}\) and \(n^{-1/7}\) in Figure~\ref{fig:support-risk}, the known-support
profiles are \(2ue^{-2u}\) and \((2u+\tfrac32u^2)e^{-2u}\). Their maxima are
\(1/e\) at \(u=1/2\) and \(2e^{-4/3}\) at \(u=2/3\), respectively.
At exact uniformity, \(1-D_n/m\) equals the realized missing mass. A finite-sample
bound shows how far this identity extends.

\begin{proposition}[The unseen fraction when \(m\) is given]\label{prop:shrinking}
For \(n\ge2\) and \(0\le\varepsilon\le1/2\), with \(m\) supplied,
\[
 \sup_{p\in\U_\varepsilon} n\,\E_p(1-D_n/m-M)^2
 \le C(n\varepsilon^4+\varepsilon^2)
\]
for an absolute constant \(C\).
\end{proposition}

The error is a weighted sum of the empty-cell indicators with weights \(\eta_x/m\).
Since these weights sum to zero, its mean is of second order in \(\varepsilon\).
Replacing one draw affects at most two terms, giving a variance bound of order
\(\varepsilon^2/n\). Thus, when \(m\) is known, \(1-D_n/m\) has risk \(o(1/n)\) below the first threshold. At the same tolerance, learning \(m\) from the sample costs \(K_1/n\) to first order.

\subsection{Why a fixed tolerance forces the full risk}

One can see the lower bound behind Theorem~\ref{thm:main} using only positive probabilities
on a disclosed list. Fix \(u>0\) and \(h\ge2\). Give each candidate species an independent
intensity on the grid \(u(1+\ell\delta)\), \(-h\le\ell\le h\), with symmetric initial
weights. Every normalized probability differs from uniform by at most
\(2h\delta/(1-h\delta)\) in relative terms. The weights on \(j+1\) consecutive grid points
can be perturbed, keeping total mass and mean intensity fixed for \(j\ge2\). With the signed
binomial weights the resulting change in the count density is proportional to
\[
 (u\delta)^{-j}\sum_{\ell=0}^j(-1)^{j-\ell}{j\choose\ell}L_{\ell u\delta}
 \ \longrightarrow\ A_j
 \quad\text{in }L^2(\Pois(u)).
\]
Choose \(\delta=(\log q)^{-2}\). For each fixed \(j\le h\) the coefficient of this perturbation can vary over an interval much wider than \(q^{-1/2}\) because \(\sqrt q\,\delta^j\to\infty\).
For any linear combination \(g\) of these directions, the information bound in Section~\suppref{sec:supp-lower}{S2}
of the supplement gives the lower bound \(\langle Y,g\rangle^2/(u\|g\|^2)\).
The counts in that argument have independent random intensities before normalization.
The transfer in the same section justifies the bound at fixed sample size and known
Poisson exposure after normalization.

The \(A_j\) are orthogonal with squared norms \(j!/u^j\) and
\(\langle Y,A_j\rangle=e^{-u}j(-1)^{j-1}\). Optimizing in \(g\) therefore gives
\(V_h^S(u)\). Every fixed positive tolerance admits this construction for every fixed \(h\)
once \(q\) is large enough. Letting \(h\) increase gives
\[
 \lim_{h\to\infty}V_h^S(u)
   =\frac{e^{-2u}}u\sum_{j\ge2}j^2\frac{u^j}{j!}
   =(1+u)e^{-u}-e^{-2u}=Q(u).
\]
At \(u=u_*\), perturbations of the positive probabilities alone exhaust the
unrestricted coefficient \(K\). At every finite \(h\), knowing the number of unobserved
species still reduces the coefficient, as \eqref{eq:profile-constants} shows.

\section{Discussion}\label{sec:discussion}

For a fixed-size survey with an unknown number of species, a bound on departures from
uniformity affects both the precision of estimation and the count summaries needed to attain it.
If \(\varepsilon_n=O(n^{-\alpha})\) for some \(\alpha>0\), the full frequency counts
allow a strict improvement on the unrestricted risk coefficient
(Corollary~\ref{cor:endpoints}). The distinct count alone matches the full-data minimax
risk to first order precisely when \(\varepsilon_n=o(n^{-1/4})\)
(Propositions~\ref{prop:distinct-risk} and~\ref{prop:distinct-critical}).

Here the bound on relative departures from uniformity is supplied to the statistician.
The critical-scale correction uses that bound to set the length of the normal-mean interval.
Whether a single procedure can attain the same constants across unknown tolerances is an open
question.

A related problem concerns the probability that the next draw lies in the known neighborhood of some species seen exactly \(k\) times (\(k\ge1\)). The effect of those
neighborhoods on the minimax risk is studied by \citet{YY}.

\paragraph*{Machine-checked parts}
The Poisson statement of Theorem~\ref{thm:main}, that \((\Phi_1-e^{-u_*}(Z-t))/t\) has risk at most \(K/t\)
for every law on a countable alphabet and every \(t>0\), together with \(K=\max_{u>0}Q(u)\); the constants
\(K_2^S=1/e\) and \(K_3^S=2e^{-4/3}\) of Corollary~\ref{cor:known-bands}; and Proposition~\ref{prop:shrinking},
with \(C=4\), are formalized in Lean~4 (version~4.36.0) with the Mathlib library. The kernel checks every proof,
and the verified theorems depend only on the three standard axioms \texttt{propext}, \texttt{Classical.choice} and
\texttt{Quot.sound}. The Lean source is \codepkg.

\begin{acks}[Acknowledgments]
Jinran Yi is also affiliated with the Department of Applied Mathematics and Computer Science, Technical University
of Denmark. Lei You is also affiliated with the Department of Engineering Technology
and Didactics, Technical University of Denmark. Lei You is the corresponding author.
\end{acks}
\ifdefined%
  \clearpage
  \specialsection*{Supplementary material}
  \setcounter{section}{0}%
  \renewcommand{\theHsection}{S\arabic{section}}%
\else
\begin{supplement}
\stitle{Supplement to \textquotedblleft Minimax Missing-Mass Estimation Beyond Uniformity\textquotedblright}
\sdescription{Proofs for the two sampling experiments, the lower bounds with unknown support,
and verification of the numerical constants.}
\end{supplement}
\begin{supplement}
\stitle{Code package}
\sdescription{Programs for the numerical constants and the figure, and the Lean~4 source of the machine-checked results.}
\end{supplement}
\fi
\section*{Statement on AI use}
The authors directed the research and made the final decisions on the
mathematical content and presentation. We drafted and revised all sections of
the paper and its supplement with the assistance of generative AI agents.
These tools also assisted with proof development and verification, literature
review, numerical computations and figure preparation.
AI agents completed the formal proofs of selected results in Lean~4.
We take full responsibility for the entire submission.
\ifdefined%
  \clearpage
  \specialsection*{Supplementary material}
  \setcounter{section}{0}%
  \renewcommand{\theHsection}{S\arabic{section}}%
  \clearpage
  \specialsection*{Supplementary material}
  \setcounter{section}{0}%
  \renewcommand{\theHsection}{S\arabic{section}}%
\fi
\bibliography{refs}
\end{document}